\documentclass[numbers=enddot,12pt,final,onecolumn,notitlepage]{scrartcl}%
\usepackage[headsepline,footsepline,manualmark]{scrlayer-scrpage}
\usepackage[all,cmtip]{xy}
\usepackage{amssymb}
\usepackage{amsmath}
\usepackage{amsthm}
\usepackage{framed}
\usepackage{comment}
\usepackage{color}
\usepackage{hyperref}
\usepackage[sc]{mathpazo}
\usepackage[T1]{fontenc}
\usepackage{tikz}
\usepackage{needspace}
\providecommand{\U}[1]{\protect\rule{.1in}{.1in}}
\theoremstyle{definition}
\newtheorem{theo}{Theorem}[section]
\newenvironment{theorem}[1][]
{\begin{theo}[#1]\begin{leftbar}}
{\end{leftbar}\end{theo}}
\newtheorem{lem}[theo]{Lemma}
\newenvironment{lemma}[1][]
{\begin{lem}[#1]\begin{leftbar}}
{\end{leftbar}\end{lem}}
\newtheorem{prop}[theo]{Proposition}
\newenvironment{proposition}[1][]
{\begin{prop}[#1]\begin{leftbar}}
{\end{leftbar}\end{prop}}
\newtheorem{defi}[theo]{Definition}

\newtheorem{remk}[theo]{Remark}
\newenvironment{remark}[1][]
{\begin{remk}[#1]\begin{leftbar}}
{\end{leftbar}\end{remk}}
\newtheorem{coro}[theo]{Corollary}
\newenvironment{corollary}[1][]
{\begin{coro}[#1]\begin{leftbar}}
{\end{leftbar}\end{coro}}
\newtheorem{conv}[theo]{Convention}
\newenvironment{convention}[1][]
{\begin{conv}[#1]\begin{leftbar}}
{\end{leftbar}\end{conv}}
\newtheorem{quest}[theo]{Question}
\newenvironment{question}[1][]
{\begin{quest}[#1]\begin{leftbar}}
{\end{leftbar}\end{quest}}
\newtheorem{warn}[theo]{Warning}

\newtheorem{conj}[theo]{Conjecture}

\newtheorem{exam}[theo]{Example}
\newenvironment{example}[1][]
{\begin{exam}[#1]\begin{leftbar}}
{\end{leftbar}\end{exam}}

\newcommand{\arinj}{\ar@{_{(}->}}
\newcommand{\arinjrev}{\ar@{^{(}->}}
\newcommand{\arsurj}{\ar@{->>}}
\newcommand{\arelem}{\ar@{|->}}
\newcommand{\arback}{\ar@{<-}}

\newcommand{\set}[1]{\left\{ #1 \right\}}
\newcommand{\abs}[1]{\left| #1 \right|}
\newcommand{\tup}[1]{\left( #1 \right)}
\newcommand{\ive}[1]{\left[ #1 \right]}
\newcommand{\QQ}{\mathbb{Q}}
\newcommand{\VV}{\mathbb{V}}
\newcommand{\R}{\mathcal{R}}
\newcommand{\Po}{\mathcal{P}}
\newcommand{\K}{\mathcal{K}}
\newcommand{\Oo}{\mathcal{O}}
\let\sumnonlimits\sum
\let\prodnonlimits\prod
\let\cupnonlimits\bigcup
\let\capnonlimits\bigcap
\let\bigoplusnonlimits\bigoplus
\renewcommand{\sum}{\sumnonlimits\limits}
\renewcommand{\prod}{\prodnonlimits\limits}
\renewcommand{\bigcup}{\cupnonlimits\limits}
\renewcommand{\bigcap}{\capnonlimits\limits}
\renewcommand{\bigoplus}{\bigoplusnonlimits\limits}

\newenvironment{noncompile}{}{}
\excludecomment{noncompile}
\ihead{Phylogenetic greedoids}
\ohead{page \thepage}
\begin{document}

\title{Positive Greedoids from Concave Phylogenetic Functions}
\author{Darij Grinberg\thanks{Drexel University, Philadelphia, PA, USA.
\href{mailto:darijgrinberg@gmail.com}{\texttt{darijgrinberg@gmail.com}}%
}\ \ and Benjamin Liber\thanks{Drexel University, Philadelphia, PA, USA.
\href{mailto:bl839@drexel.edu}{\texttt{bl839@drexel.edu}}}}
\date{December 1, 2026}
\maketitle

\begin{abstract}
\textbf{Abstract.} Given a rooted tree with a chosen set $X$ of leaves, we
identify a wide class of ``concave phylogenetic functions'' on subsets of $X$
that measure some notion of ``biodiversity'' of the subset. This class
includes several functions appearing in the biology literature, such as
phylogenetic diversity, as well as a ``perimeter'' function that underlies
Bhargava's theory of generalized factorials. We show that for each such
function, the subsets of $X$ that maximize it (among all subsets of their
size) form a ``positive greedoid'': a greedoid represented by a rational
matrix whose stalactic minors (the minors formed by the first $k$ rows and any $k$ columns) are all nonnegative. Thus, for any given size, the
maximizing subsets of that size form a positroid. \medskip


\end{abstract}

A classical fact says that the product $\prod_{i<j}\left(  a_{i}-a_{j}\right)
$ of the pairwise differences between $n$ integers $a_{1},a_{2},\ldots,a_{n}$
is always divisible by the analogous product $\prod_{i<j}\left(  i-j\right)  $
for the $n$ integers $1,2,\ldots,n$. To a combinatorialist, this is explained
by the fact that the absolute value of the quotient counts semistandard Young
tableaux\footnote{To be more precise: If two of the $a_{i}$ are equal, then
the quotient is $0$. Otherwise, reorder the $a_{i}$ and translate them so that
$a_{1}>a_{2}>\cdots>a_{n}>0$; then, $\prod_{i<j}\left(  a_{i}-a_{j}\right)
\diagup\prod_{i<j}\left(  j-i\right)  $ is the number of semistandard tableaux
of shape $\left(  a_{1}-n+1,\ a_{2}-n+2,\ \ldots,\ a_{n}\right)  $ and entries
in $\left\{  1,2,\ldots,n\right\}  $. See, e.g., \cite[\S 8.5, (7)]{Aigner}. (The result goes back to MacMahon.)}.
An algebraist would instead view this absolute value as the dimension of an irreducible
(Weyl) representation of $\operatorname*{GL}\nolimits_{n}$. Bhargava, in
\cite{Bhargava2000}, instead took a number-theoretical perspective and asked a
more general question: Given a set $S$ of integers\footnote{This was later generalized
to elements of a Dedekind domain.} and an integer $n\in\mathbb{N}$ with
$\left\vert S\right\vert \geq n$, how can we find the greatest common divisor
of all products $\prod_{i<j}\left(  a_{i}-a_{j}\right)  $ over all $n$-tuples
$\left(  a_{1},a_{2},\ldots,a_{n}\right)  \in S^{n}$ ? He proposed a theory of
\textquotedblleft generalized factorials\textquotedblright\ to answer this and
several related questions (such as constructing a basis for the polynomials
that take integer values on $S$). His approach works \textquotedblleft one
prime at a time\textquotedblright, transforming the question into the problem
of minimizing the $p$-valuation of $\prod_{i<j}\left(  a_{i}-a_{j}\right)  $
for each prime $p$; the latter essentially asks how to choose $n$ elements in
$S$ that are \textquotedblleft as far apart as possible\textquotedblright\ in
the $p$-adic metric. More precisely, what is being maximized is the sum of the
\textquotedblleft$p$-dissimilarities\textquotedblright\ $d_{p}(x,y):=-v_{p}%
(x-y)$ over distinct chosen elements, rather than the sum of the usual
$p$-adic distances $p^{-v_{p}(x-y)}$. These dissimilarities satisfy the
ultrametric inequality, although they need not be positive. Extensions and
generalizations appear in \cite{Bhargava2009}.

A few years later, Steel \cite{Steel2005} and Pardi and Goldman
\cite{PardiGoldman2005} came to a similar problem from the very different
direction of conservation biology. They were looking for an algorithm to
choose $n$ species from an evolutionary phylogenetic tree that had the largest
possible genetic diversity among them. The settings are related through rooted
trees: Up to a constant addend, the pairwise $p$-dissimilarities on a finite
set $S\subseteq\mathbb{Z}$ can be realized as leaf-to-leaf distances of an
ultrametric rooted tree. However, the diversity measures are different:
Bhargava's measure is (in the ultrametric language) the sum of the pairwise
$p$-dissimilarities between the $n$ chosen nodes, whereas Steel's is the total
edge-weight of the minimal subtree that connects them. Yet, in both cases, the
optimal subsets were shown to be constructable by a greedy algorithm.

It did not take long for Moulton, Semple and Steel \cite[Theorem~3.2]%
{Moulton_Semple_Steel_2007} to explain -- in the biodiversity setting -- this
algorithmic solution by a known combinatorial structure: that of a
\emph{greedoid}, a \textquotedblleft noncommutative\textquotedblright%
\ analogue of a matroid that retains the connection to the greedy algorithm
while loosening the closure-under-subsets requirement. In the rooted setting,
they showed that the $n$-element subsets of maximum diversity, taken over all
sizes $n$, form a so-called \emph{strong greedoid} (which, among other things,
entails that for any given size $n$, they are the bases of a matroid).

In \cite[Theorem~25]{GrinbergPetrov2021}, the first author and Petrov observed
that the same is true in Bhargava's setting; later, the first
author showed \cite[Theorem 3.1]{GrinbergGEG} that this strong greedoid is a \emph{Gaussian
elimination greedoid}, a greedoid analogue of a representable matroid. That
is, the $n$-element subsets that maximize the sum of (ultrametric) pairwise
dissimilarities between their elements are precisely the sets of columns in
which a certain matrix has non-zero determinants in its first $n$ rows.

\begin{noncompile}
This connected the ultrametric combinatorial problem back to its algebraic
origins, although the matrix was constructed over any sufficiently large
field, including $\mathbb{Q}$ and sufficiently large finite fields. (In its
essence, the construction is nevertheless quite close to its $p$-adic origins;
it uses a version of polynomials as stand-ins for $p$-adic numbers.)
\end{noncompile}

In the present work, we will show that both of these developments are
particular cases of a general theory that retains most of their features.
Namely, we define a general class of \textquotedblleft diversity
metrics\textquotedblright\ on a phylogenetic tree, which we call the
\emph{(transformed) concave phylogenetic functions}; these include Bhargava's
sum of pairwise dissimilarities, Steel's phylogenetic diversity, as well as
some more metrics from recent biology literature. We show that each of these
metrics gives rise to a Gaussian elimination greedoid. Our construction gives
a representation over $\mathbb{Q}$, and thus (by reduction) over all fields of
sufficiently large characteristic; however, unlike in \cite{GrinbergGEG}, we have no
good bounds on the necessary characteristic (a question for further study).
Furthermore, the representing matrix has nonnegative stalactic minors (the
minors obtained by intersecting its first $k$ rows with any $k$ columns)\footnote{But its other minors are not necessarily nonnegative! See Example~\ref{exa.not-totally-nonnegative}.}, which makes it a
\textquotedblleft\emph{positive greedoid}\textquotedblright, a greedoid
analogue of a positroid.

\section{The Setup}

Like the biologists, we start with a phylogenetic tree, not an ultrametric
space; the two settings are not that far apart (cf. \cite{Lemin} for real
ultrametric spaces). However, as in \cite{GrinbergGEG}, we allow distances to
live in an arbitrary totally ordered abelian group rather than in $\mathbb{R}$.

We fix a finite rooted tree $T=\left(  V,E\right)  $ with root $r$, and we let
$X$ be a set of some leaves of $T$. (It need not contain all the leaves.) For
any two vertices $u$ and $v$ of $T$, we let $\left[  u\rightarrow v\right]  $
denote the unique path from $u$ to $v$; this is a set containing both vertices
and edges. If $e$ is an edge or a vertex of $T$, then%
\[
X\left(  e\right)  :=\left\{  x\in X\ \mid\ e\in\left[  r\rightarrow x\right]
\right\}
\]
denotes the set of all leaves in $X$ whose path from $r$ contains $e$; we call
these leaves the \emph{descendants} of $e$.

We fix a totally ordered abelian group $\mathbb{V}$, written additively. (In
applications, it is commonly $\mathbb{R}$, but other examples such as a
lexicographically ordered $\mathbb{R}^{n}$ also have their uses\footnote{Such
a group can be used to encode lexicographic preferences.}.) As usual, the
total order is required to respect addition (i.e., if $a\leq b$, then $a+c\leq
b+c$). For each edge $e\in E$, we let $\phi_{e}:\left\{  0,1,\ldots,\left\vert
X\left(  e\right)  \right\vert \right\}  \rightarrow\mathbb{V}$ be an
arbitrary function that is \emph{discretely concave}, meaning that the
differences
\[
c_{e}\left(  j\right)  :=\phi_{e}\left(  j-1\right)  -\phi_{e}\left(
j\right)  \ \ \ \ \ \ \ \ \ \ \text{for all }j\in\left\{  1,2,\ldots
,\left\vert X\left(  e\right)  \right\vert \right\}
\]
satisfy the inequalities%
\begin{equation}
c_{e}(j)\leq c_{e}(j+1)\qquad\text{for all }1\leq j<|X\left(  e\right)  |.
\label{eq.c-inc}%
\end{equation}
Let $2^{X}$ be the set of all subsets of $X$. Now, for a family $\phi=\left(
\phi_{e}\right)  _{e\in E}$ of discretely concave functions (one for each edge
$e\in E$), we define a function $\Psi_{\phi}:2^{X}\rightarrow\mathbb{V}$ by%
\begin{equation}
\Psi_{\phi}\left(  Y\right)  :=\sum_{e\in E}\phi_{e}\left(  \left\vert Y\cap
X\left(  e\right)  \right\vert \right)  \ \ \ \ \ \ \ \ \ \ \text{for each
}Y\subseteq X. \label{eq.Psiphi}%
\end{equation}
We call $\Psi_{\phi}$ a \emph{concave phylogenetic function}. If, furthermore,
we are given a strictly increasing function $h_{k}:\mathbb{V}\rightarrow
\mathbb{V}$ for each $k\in\left\{  0,1,\ldots,|X|\right\}  $, then the
function $\Lambda_{\phi}:2^{X}\rightarrow\mathbb{V}$ defined by
\begin{equation}
\Lambda_{\phi}(Y)=h_{|Y|}\left(  \Psi_{\phi}(Y)\right)
\ \ \ \ \ \ \ \ \ \ \text{for each }Y\subseteq X \label{eq.Lamphi}%
\end{equation}
is called a \emph{transformed concave phylogenetic function}.

For any given $k\in\mathbb{N}$, we say that a $k$-element subset $Y$ of $X$ is
$\Psi_{\phi}$\emph{-maximizing} if it has the largest value of $\Psi_{\phi
}\left(  Y\right)  $ among all $k$-element subsets of $X$. Thus, for each
$k\leq\left\vert X\right\vert $, there is at least one $\Psi_{\phi}%
$-maximizing $Y\in2^{X}$ of size $k$. (We do not compare subsets of different
sizes.) Note that the transformed function $\Lambda_{\phi}$ from
(\ref{eq.Lamphi}) has the same maximizing subsets of each cardinality as the
function $\Psi_{\phi}$ from which it is obtained\footnote{Indeed, let $k\geq
0$. Let $Y$ and $Z$ be two $k$-element subsets of $X$. Then, (\ref{eq.Lamphi})
shows that $\Lambda_{\phi}\left(  Y\right)  =h_{k}\left(  \Psi_{\phi}\left(
Y\right)  \right)  $ and $\Lambda_{\phi}\left(  Z\right)  =h_{k}\left(
\Psi_{\phi}\left(  Z\right)  \right)  $. Hence, we obtain the chain of
equivalences%
\begin{align}
\left(  \Lambda_{\phi}\left(  Y\right)  \geq\Lambda_{\phi}\left(  Z\right)
\right)  \  &  \Longleftrightarrow\ \left(  h_{k}\left(  \Psi_{\phi}\left(
Y\right)  \right)  \geq h_{k}\left(  \Psi_{\phi}\left(  Z\right)  \right)
\right) \nonumber\\
&  \Longleftrightarrow\ \left(  \Psi_{\phi}\left(  Y\right)  \geq\Psi_{\phi
}\left(  Z\right)  \right)  \label{eq.fn.transf-max.1}%
\end{align}
(since $h_{k}$ is strictly increasing).
\par
Now, forget that we fixed $Y$ and $Z$. Recall that a $k$-element set $Y$ of
$X$ is $\Lambda_{\phi}$-maximizing if and only if it satisfies $\Lambda_{\phi
}\left(  Y\right)  \geq\Lambda_{\phi}\left(  Z\right)  $ for all $k$-element
subsets $Z$ of $X$; likewise, a $k$-element set $Y$ of $X$ is $\Psi_{\phi}%
$-maximizing if and only if it satisfies $\Psi_{\phi}\left(  Y\right)
\geq\Psi_{\phi}\left(  Z\right)  $ for all $k$-element subsets $Z$ of $X$. But
by (\ref{eq.fn.transf-max.1}), the latter two inequalities $\Lambda_{\phi
}\left(  Y\right)  \geq\Lambda_{\phi}\left(  Z\right)  $ and $\Psi_{\phi
}\left(  Y\right)  \geq\Psi_{\phi}\left(  Z\right)  $ are equivalent. Hence, a
$k$-element subset $Y$ of $X$ is $\Lambda_{\phi}$-maximizing if and only if it
is $\Psi_{\phi}$-maximizing. In other words, $\Lambda_{\phi}$ has the same
maximizing $k$-element subsets as $\Psi_{\phi}$.}. Note also that the empty
set $\varnothing$ and the whole set $X$ are always $\Psi_{\phi}$-maximizing
(and $\Lambda_{\phi}$-maximizing), since they have no competition; thus, the
values $\Psi_{\phi}\left(  \varnothing\right)  $ and $\Psi_{\phi}\left(
X\right)  $ are irrelevant in the determination of the maximizers.

Let $\mathcal{M}_{\phi}$ denote the set of all $\Psi_{\phi}$-maximizing sets
$Y\in2^{X}$.

For any $n \in\mathbb{Z}$, we let $\left[  n\right]  $ denote the set
$\left\{  1,2,\ldots,n\right\}  $. If $M=\left(  m_{x,y}\right)  _{x\in\left[
p\right]  ,\ y\in\left[  q\right]  }$ is a $p\times q$-matrix, and if
$U=\left\{  u_{1}<u_{2}<\cdots<u_{i}\right\}  \subseteq\left[  p\right]  $ and
$V=\left\{  v_{1}<v_{2}<\cdots<v_{j}\right\}  \subseteq\left[  q\right]  $,
then $M_{U}^{V}$ shall denote the submatrix $\big(  m_{u_{x},v_{y}}\big)
_{x\in\left[  i\right]  ,\ y\in\left[  j\right]  }$ of $M$.
The determinant $\det\left(M_U^V\right)$ of such a submatrix (if $\abs{U} = \abs{V}$) is called a \emph{minor} of $M$. If $U = \left[k\right]$ for some $k \in \mathbb{N}$, then this minor is said to be \emph{stalactic}.

If $Z$ is any finite totally ordered set, then we let $\rho_{Z}$ be the
(unique) order-preserving bijection from $\left[  \left\vert Z\right\vert
\right]  $ to $Z$.

Set $n:=|X|$. Our main result is the following:

\begin{theorem}
\label{thm.main} The set $\mathcal{M}_{\phi}$ (for a given family $\phi$) is a
\emph{positive greedoid} representable over $\mathbb{Q}$. This means that,
after suitably choosing a total order on $X$, there exists a matrix
$A\in\mathbb{Q}^{n\times n}$ whose stalactic minors $\det\left(  A_{\left[
k\right]  }^{\rho_{X}^{-1}(Y)}\right)  $ (for all $k\geq0$ and all $k$-element
subsets $Y$ of $X$) are nonnegative, and such that for each $k\geq0$,
\[
\text{a $k$-element subset $Y$ of $X$ is $\Psi_{\phi}$-maximizing if and only
if $\det\left(  A_{\left[  k\right]  }^{\rho_{X}^{-1}(Y)}\right)  \neq0$.}%
\]

\end{theorem}

In particular, the collections of maximizing sets of sizes $1,2,\ldots,n$ form
a \emph{complete flag positroid} in the sense of \cite[Definition~1.2]%
{BoretskyEurWilliams}. We note that the matrix $A$ cannot always be chosen to
be totally nonnegative (that is, with all minors nonnegative); only the minors
$\det\left(  A_{\left[  k\right]  }^{\rho_{X}^{-1}(Y)}\right)  $ are
guaranteed to be nonnegative.

\begin{figure}[ptbh]
\centering\begin{tikzpicture}[
vertex/.style={circle,fill=black,inner sep=0pt,minimum size=4pt},
line width=0.6pt]
\node[vertex,label=above:$r$] (root) at (0,0) {};
\node[vertex,label=left:$u$] (left) at (-1,-0.9) {};
\node[vertex,label=right:$v$] (right) at (1,-0.9) {};
\node[vertex,label=below:$a$] (a) at (-1.5,-1.8) {};
\node[vertex,label=below:$b$] (b) at (-0.5,-1.8) {};
\node[vertex,label=below:$c$] (c) at (0.5,-1.8) {};
\node[vertex,label=below:$d$] (d) at (1.5,-1.8) {};
\draw (root) -- (left) (root) -- (right)
(left) -- (a) (left) -- (b)
(right) -- (c) (right) -- (d);
\end{tikzpicture}\caption{The rooted binary tree in
Example~\ref{exa.not-totally-nonnegative}.}%
\label{fig.binary-tree}%
\end{figure}
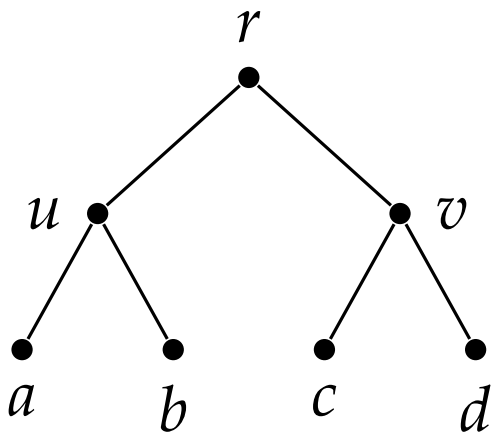

\begin{example}
\label{exa.not-totally-nonnegative} Take $\mathbb{V}=\mathbb{Z}$ and
$X=\{a,b,c,d\}$. Let $T=\left(  V,E\right)  $ be a rooted tree whose root $r$
has two children $u,v$, where child $u$ in turn has two children $a$ and $b$,
while child $v$ has two children $c$ and $d$. These four children $a,b,c,d$
are leaves. (See Fig.~\ref{fig.binary-tree}.) For each of the two edges $e$
leaving the root, set $\phi_{e}(j)=\min\{j,1\}$, and for each of the four
remaining edges $e$ set $\phi_{e}(j)=0$. These functions $\phi_{e}$ are
discretely concave. We have%
\begin{align*}
\Psi_{\phi}\left(  \left\{  a,b,c\right\}  \right)   &  =\phi_{ru}\left(
2\right)  +\phi_{rv}\left(  1\right)  +\phi_{ua}\left(  1\right)  +\phi
_{ub}\left(  1\right)  +\phi_{vc}\left(  1\right)  +\phi_{vd}\left(  0\right)
\\
&  =1+1+0+0+0+0=2.
\end{align*}
All subsets $Y$ of $X$ of sizes $0,1,3,4$ are $\Psi_{\phi}$-maximizing. A
$2$-element subset is $\Psi_{\phi}$-maximizing precisely when it contains one
element of $\{a,b\}$ and one element of $\{c,d\}$. For the ordering $a,b,c,d$,
a representing matrix $A$ with nonnegative stalactic minors, as described in
Theorem \ref{thm.main}, is
\[
A=%
\begin{pmatrix}
1 & 1 & 1 & 1\\
0 & 0 & 1 & 1\\
1 & 0 & 0 & 1\\
0 & 0 & 0 & 1
\end{pmatrix}
.
\]
Indeed, its stalactic minors of sizes $1$, $3$ and $4$ are all $1$, while its
stalactic minors of size $2$ are $0$ on $\{a,b\}$ and $\{c,d\}$ and $1$ on the
other pairs. Thus, a $k$-element subset $Y$ of $X$ is $\Psi_{\phi}$-maximizing
if and only if $\det\left(  A_{\left[  k\right]  }^{\rho_{X}^{-1}(Y)}\right)
\neq0$.

Nevertheless, no ordering of $X$ admits a totally nonnegative representing
matrix. Indeed, suppose that $B$ were such a matrix. Since all singletons are
maximizing, every entry of its first row is strictly positive. Dividing each
column by its first entry preserves total nonnegativity and the vanishing
pattern of stalactic minors, so we may assume that its first row is $(1,1,1,1)$.
Write its second row as $(r_{1},r_{2},r_{3},r_{4})$. Nonnegativity of the
minors in the first two rows gives $r_{1}\leq r_{2}\leq r_{3}\leq r_{4}$. The
prescribed zero minors say that these four entries form two equal pairs with
distinct values. Thus
\[
r_{1}=r_{2}=\alpha<\beta=r_{3}=r_{4}.
\]
For each $i\in\{3,4\}$, total nonnegativity now gives
\begin{align*}
0  &  \leq\det B_{\{1,i\}}^{\{1,2\}}=B_{i,2}-B_{i,1}%
\ \ \ \ \ \ \ \ \ \ \text{and}\\
0  &  \leq\det B_{\{1,2,i\}}^{\{1,2,3\}}=(\beta-\alpha)(B_{i,1}-B_{i,2}).
\end{align*}
Hence $B_{i,1}=B_{i,2}$ for $i=3,4$. The first two columns of $B$ are
therefore identical, contradicting $\det B\neq0$ (which is required because
$X$ is $\Psi_{\phi}$-maximizing).
\end{example}

Theorem \ref{thm.main} has the following consequences:

\begin{corollary}
\label{cor.positroid}For each $k\leq\left\vert X\right\vert $, the $\Psi
_{\phi}$-maximizing $k$-element sets $Y\in2^{X}$ are the bases of a positroid
(with respect to the order in Theorem~\ref{thm.main}). (A positroid means a
matroid represented by a matrix whose all maximal minors are nonnegative; see
\cite[Definition~2.1]{PoSpWi} for details.)
\end{corollary}

\begin{corollary}
\label{cor.sg}The set $\mathcal{M}_{\phi}$ is a \emph{strong greedoid},
meaning that it has the following three properties:

\begin{enumerate}
\item[\textbf{(a)}] We have $\varnothing\in\mathcal{M}_{\phi}$.

\item[\textbf{(b)}] If $B\in\mathcal{M}_{\phi}$ is nonempty, then there exists
$b\in B$ such that $B\setminus\left\{  b\right\}  \in\mathcal{M}_{\phi}$.

\item[\textbf{(c)}] If $A,B\in\mathcal{M}_{\phi}$ satisfy $\left\vert
B\right\vert =\left\vert A\right\vert +1$, then there exists some $b\in
B\setminus A$ such that $A\cup\left\{  b\right\}  \in\mathcal{M}_{\phi}$ and
$B\setminus\left\{  b\right\}  \in\mathcal{M}_{\phi}$.
\end{enumerate}
\end{corollary}

Corollary \ref{cor.positroid} follows immediately from Theorem \ref{thm.main},
whereas Corollary \ref{cor.sg} follows from Theorem \ref{thm.main} using the
fact that any Gaussian elimination greedoid (i.e., a greedoid characterized by
a matrix $A$ as in Theorem \ref{thm.main}, sans the nonnegativity) is a strong
greedoid (see \cite[arXiv version v5, Theorem 1.6]{GrinbergGEG} and references therein).

The proof of Theorem \ref{thm.main} will occupy much of this work. This proof
was found by GPT-6, though it has several ingredients in common with the proof
in \cite{GrinbergGEG}\footnote{We also have an independent, purely
combinatorial, proof of Corollary \ref{cor.sg}.}. First, however, we shall
present a little zoo of concave phylogenetic functions that have appeared in
the wild; Theorem \ref{thm.main} yields a positive greedoid for each of them.

\section{\label{sec.exa}Examples of Concave Phylogenetic Functions}

In the following five examples, we assume that the tree $T$ is equipped with a
length function $\ell:E\rightarrow\mathbb{V}_{\geq0}$, which assigns a
nonnegative element of $\mathbb{V}$ to each edge of $T$. In examples 3--5, we
need $\mathbb{V}=\mathbb{R}$.

\begin{enumerate}
\item The works of Steel \cite{Steel2005} and Pardi and Goldman
\cite{PardiGoldman2005} maximize the so-called \emph{phylogenetic diversity}
of a subset $Y\subseteq X$, defined by
\[
\operatorname{PD}(Y) := \sum_{e \in E(r,Y)}\ell(e),
\qquad \text{ where } E(r,Y) := E\cap\bigcup_{y\in Y}[r\to y].
\]
That is, $\operatorname{PD}(Y)$ is the sum of the lengths of all edges in the
smallest subtree of $T$ that connects all leaves in $Y$ to the root $r$.

It is easily seen that
\[
\operatorname*{PD}\left(  Y\right)  =\Psi_{\phi}\left(  Y\right)
,\ \ \ \ \ \ \ \ \ \ \text{where }\phi_{e}\left(  0\right)  =0\text{ and }%
\phi_{e}\left(  i\right)  =\ell\left(  e\right)  \text{ for all }i>0\text{.}%
\]
Thus, $\operatorname*{PD}$ is a concave phylogenetic function, since each
$\phi_{e}$ is discretely concave. Hence, $\mathcal{M}_{\phi}$ is the set of all
$\operatorname*{PD}$-maximizing subsets of $X$.

Therefore, Corollary \ref{cor.sg}
recovers \cite[Theorem~3.2]{Moulton_Semple_Steel_2007} for every nonempty
prescribed set $W$.
In detail, this reduction proceeds as follows:
Let $X_0$ be the leaf set $X$ in \cite[Theorem~3.2]{Moulton_Semple_Steel_2007},
and let $W\subseteq X_0$ be their
fixed nonempty set $W$. Contract all edges lying on paths between vertices of $W$,
so that $W$ becomes a single vertex $r_W$, and root the resulting tree at $r_W$, with chosen leaf set
$X_0\setminus W$. The lengths of the remaining edges are unchanged. If
$\operatorname{PD}_0$ denotes their original unrooted PD score and
$\operatorname{PD}_{r_W}$ denotes the rooted PD score in the contracted tree,
then
\begin{equation}
\operatorname{PD}_0(W\cup Y)
=\operatorname{PD}_0(W)+\operatorname{PD}_{r_W}(Y)
\qquad\text{for all }Y\subseteq X_0\setminus W.
\label{eq.PD-MSS}
\end{equation}
The first summand is independent of $Y$. Thus, the $\operatorname{PD}_{r_W}$-maximizing subsets $Y$ of
each cardinality are precisely the sets in the family $\mathcal{F}_W$ defined in \cite{Moulton_Semple_Steel_2007}. Corollary
\ref{cor.sg} makes this a strong greedoid on $X_0\setminus W$, and viewing
the same family on the larger ground set $X_0$, as they do, leaves the
strong-greedoid axioms unchanged.

\item The Bhargava greedoid, as studied in
\cite{GrinbergPetrov2021,GrinbergGEG}, is defined for any finite
\textquotedblleft ultra triple\textquotedblright\ (a weakening of an
ultrametric space, with an additional weight function). We shall here consider
only those ultra triples that come from phylogenetic trees; this is not a
serious restriction, since any finite ultra triple has an equivalent tree
model for the purpose of cardinality-wise maximization (see Appendix~\ref{sec.ultra-tree}). We
assume a weight function $w:X\rightarrow\mathbb{V}$ is given that assigns a
\textquotedblleft weight\textquotedblright\ $w\left(  x\right)  $ to each leaf
$x\in X$. For any two vertices $u,v \in V$, we define the \emph{distance}
between them to be $d(u,v) := \sum_{e \in E\cap [u \to v]}\ell(e)$.
For this and the next two examples, we require the
\emph{ultrametric} or \emph{molecular clock} assumption: there exists a
constant $R \in \VV$ such that
\begin{equation}
    d(r,y) = R \quad \text{ for every leaf } y \in X
    \label{eq.clock}
\end{equation}
(that is, all leaves in $X$ have the same distance from the root $r$).
Then, the
\emph{perimeter} $\operatorname*{PER}\left(  Y\right)  $ of a subset
$Y\subseteq X$ is defined as the sum $\sum_{x\in Y}w\left(  x\right)
+\sum_{\left\{  x,y\right\}  \subseteq Y}d\left(  x,y\right)  $, where the
second sum ranges over all $2$-element subsets $\left\{  x,y\right\}  $ of
$Y$. 

We assume that every $x\in X$ has an incoming edge.
(This can always be ensured by adding a new root with a zero-length edge to the old root.)
Then, it turns out that (see Appendix~\ref{app:PER} for a detailed proof) each $Y \subseteq X$ satisfies
\begin{equation}\label{eq:PER_tcpf}
\operatorname*{PER}\left(  Y\right)  =R\cdot\left\vert Y\right\vert ^{2}%
+\Psi_{\phi}\left(  Y\right)  ,\qquad\text{where }\phi_{e}\left(  i\right)
=-\ell\left(  e\right)  \cdot i^{2}+i\cdot w\left(  e\right)  ,
\end{equation}
and where $w\left(  e\right)  $ is the \textquotedblleft
edge-mark\textquotedblright\ of the weight function $w$ (that is, if the
endpoint of $e$ further away from $r$ is a leaf $x\in X$, then $w\left(
e\right)  :=w\left(  x\right)  $; in all other cases, $w\left(  e\right)
:=0$). Again, each $\phi_{e}$ is discretely concave. Moreover, the
transformation $\Psi_{\phi}(Y)\mapsto R\cdot\left\vert Y\right\vert ^{2}%
+\Psi_{\phi}(Y)$ is strictly increasing for each fixed $\left\vert
Y\right\vert $. So, $\operatorname{PER}$ is a transformed concave phylogenetic
function obtained from $\Psi_{\phi}$, and $\mathcal{M}_{\phi}$ is the set of
all $\operatorname*{PER}$-maximizing subsets of $X$, which is precisely the
Bhargava greedoid.
Hence, our Theorem~\ref{thm.main} recovers \cite[Theorem 3.1]{GrinbergGEG}, albeit only in the case when $\mathbb{K} = \mathbb{Q}$.

\item Another example is phylogenetic entropy, which was introduced by Allen,
Kon, and Bar-Yam \cite{AllenKonBarYam2009} in a more general setting (they
account for abundances of species; we do not).
The \emph{phylogenetic entropy} of a nonempty set $Y\subseteq X$ is%
\[
\operatorname{H}(Y):=-\sum_{e\in E}\frac{\left\vert Y\cap X\left(  e\right)
\right\vert }{\left\vert Y\right\vert }\log\left(  \frac{\left\vert Y\cap
X\left(  e\right)  \right\vert }{\left\vert Y\right\vert }\right)  \ell(e),
\]
where we use the convention $0\log0:=0$. We also set $\operatorname{H}%
(\emptyset):=0$. This definition is adapted from \cite{AllenKonBarYam2009}.

It turns out that, for every nonempty $Y\subseteq X$, we have
\[
\operatorname{H}(Y)=R\log\left\vert Y\right\vert +\frac{1}{\left\vert
Y\right\vert }\Psi_{\phi}(Y),\quad\text{where }\phi_{e}(i)=-\ell(e)i\log i.
\]
Again, each $\phi_{e}$ is discretely concave, so $\operatorname{H}$ is a
transformed concave phylogenetic function obtained from $\Psi_{\phi}$, and
$\mathcal{M}_{\phi}$ is the set of all $\operatorname{H}$-maximizing subsets
of $X$.

\begin{noncompile}
Moreover,
the transformation $\Psi_{\phi}(Y)\mapsto R\log\left\vert Y\right\vert
+\frac{1}{|Y|}\Psi_{\phi}(Y)$ is strictly increasing for each fixed $|Y|$ (and
the case $Y=\emptyset$ is immediate).
\end{noncompile}

\item The maximizing subsets in the previous three examples (with $w=0$ in
Example 2) are recovered by a one-parameter family of biodiversity measures
known as \emph{phylogenetic generalized entropies}, introduced by Pavoine,
Love, and Bonsall \cite{PLB09}. We continue to assume the ultrametric
condition \eqref{eq.clock}, and as in the previous example, we do not account for differences
in species abundance.

For a nonempty subset $Y\subseteq X$ and $q\geq0$, the \emph{phylogenetic
generalized entropy of order $q$} of $Y$, whose definition we adapt from Chao,
Chiu, and Jost \cite{Chao2016}, is
\[
\operatorname{I}_{q}(Y):=%
\begin{cases}
\displaystyle\frac{1}{q-1}\left[  R-\sum_{e\in E}\left(  \frac{\left\vert
Y\cap X(e)\right\vert }{|Y|}\right)  ^{q}\ell(e)\right]  , & \text{if }%
q\neq1;\\
\displaystyle-\sum_{e\in E}\frac{\left\vert Y\cap X(e)\right\vert }{\left\vert
Y\right\vert }\log\left(  \frac{\left\vert Y\cap X(e)\right\vert }{\left\vert
Y\right\vert }\right)  \ell(e), & \text{if }q=1.
\end{cases}
\]
Thus, $\operatorname{I}_{1}(Y)=\operatorname{H}(Y)$. We also set
$\operatorname{I}_{q}(\emptyset):=0$.

Here we use the conventions $0^{0}:=1$ when $q=0$ and $0\log0:=0$ when $q=1$.
Note that $\operatorname{I}_{0}\left(  Y\right)  $ is constant over nonempty
subsets $Y$. However, if we define $\operatorname{I}_{0^{+}}(Y):=\lim
_{q\rightarrow0^{+}}\operatorname{I}_{q}(Y)$ for every nonempty $Y\subseteq
X$, then we obtain $\operatorname{I}_{0^{+}}(Y)=\operatorname{PD}(Y)-R$.
Setting $\operatorname{I}_{0^{+}}(\emptyset):=0$, we see that
$\operatorname{I}_{0^{+}}$ and $\operatorname{PD}$ have the same maximizing subsets.

For $q\in\lbrack0,1)\cup(1,\infty)$, it turns out that, for every nonempty
$Y\subseteq X$,
\[
\operatorname{I}_{q}(Y)=\frac{R}{q-1}+\frac{1}{\left\vert q-1\right\vert
\left\vert Y\right\vert ^{q}}\Psi_{\phi}(Y),\quad\text{where }\phi_{e}(i)=%
\begin{cases}
\ell(e)i^{q}, & \text{if }0\leq q<1;\\
-\ell(e)i^{q}, & \text{if }q>1.
\end{cases}
\]
Again, each $\phi_{e}$ is discretely concave.
Thus, $\operatorname{I}_{q}$ is a transformed concave phylogenetic function
obtained from $\Psi_{\phi}$, and $\mathcal{M}_{\phi}$ is the set of all
$\operatorname{I}_{q}$-maximizing subsets of $X$.

In particular, the cases $q\rightarrow0^{+}$, $q=1$, and $q=2$ recover the
maximizing subsets of $\operatorname{PD}$, $\operatorname{H}$, and
$\operatorname{PER}$ with $w=0$, respectively.

\item We now return to the general setting and no longer assume the
ultrametric condition \eqref{eq.clock}. The \emph{fair proportion
index}, described in \cite{FisMarFra22}, assigns, to each species $x\in X$, a
share of the evolutionary history represented by the phylogenetic tree. It is
defined by $\operatorname{FP}(x):=\sum_{e\in E\cap\lbrack r\rightarrow x]}\frac
{\ell(e)}{\left\vert X\left(  e\right)  \right\vert }$. Thus, the length of
each edge is divided equally among its descendant species.

For a subset $Y\subseteq X$, the \emph{fair proportion} of $Y$ is given by
$\operatorname{FP}(Y):=\sum_{x\in Y}\operatorname{FP}(x)$. It turns out that
\[
\operatorname{FP}(Y)=\Psi_{\phi}(Y),\quad\text{where }\phi_{e}(i):=\frac
{\ell(e)}{\left\vert X\left(  e\right)  \right\vert }i.
\]
(This definition of $\phi_{e}\left(  i\right)  $ applies when $X(e)\neq
\varnothing$; if $X(e)=\varnothing$, define $\phi_{e}(0):=0$ instead.) Each
$\phi_{e}$ is linear and hence discretely concave. Thus, $\Psi_{\phi}$ is a
concave phylogenetic function and $\mathcal{M}_{\phi}$ is the set of all
$\operatorname{FP}$-maximizing subsets of $X$. Moreover, unlike the previous
examples, the functions $\phi_{e}$ depend on the edge $e$ not only through its
length $\ell(e)$ but also through the number $\left\vert X\left(  e\right)
\right\vert $ of descendants. However, the linearity of $\phi_{e}$ renders
$\mathcal{M}_{\phi}$ fairly trivial in this case: a $k$-element set
$Y\subseteq X$ is $\operatorname*{FP}$-maximizing if and only if it consists
of the $k$ elements $x\in X$ with the largest (individual) fair proportions
(allowing arbitrary choices when ties exist).
\end{enumerate}

\begin{noncompile}
\footnote{For the connection between real ultrametric spaces and their ball
hierarchies, cf.\ \cite{Lemin}. In a finite ultrametric space, the nonempty
balls together with the singletons form a laminar family, giving a rooted
tree. Regard the singletons as balls of a very small radius. Define edge
lengths on the tree as differences of the radii of the respective balls. The
resulting path distances have the form $2d(x,y)+C$. Doubling the leaf weights
at the same time changes each $k$-element perimeter to $2\operatorname{PER}%
(Y)+C\binom{k}{2}$, so its maximizers are unchanged.}
\end{noncompile}

\section{Proof, Preparation: \textquotedblleft Polynomials\textquotedblright%
\ with $\mathbb{V}$-exponents}

We prepare for the proof of Theorem \ref{thm.main} by introducing a convenient
algebraic framework, as in \cite{GrinbergGEG}.

Let $\mathcal{R}:=\mathbb{Q}\left[  \mathbb{V}\right]  $ be the group algebra
of the group $\mathbb{V}$ over $\mathbb{Q}$. This is a $\mathbb{Q}$-vector
space with basis $\left(  t^{\alpha}\right)  _{\alpha\in\mathbb{V}}$ (where
the $t^{\alpha}$'s are symbols); it becomes a commutative $\mathbb{Q}$-algebra
with unity $t^{0}$ and with multiplication defined by%
\[
t^{\alpha}t^{\beta}=t^{\alpha+\beta}\ \ \ \ \ \ \ \ \ \ \text{for all }%
\alpha,\beta\in\mathbb{V}.
\]

The group $\mathbb{V}$ has a submonoid $\mathbb{V}_{\geq0}:=\left\{  \alpha
\in\mathbb{V}\ \mid\ \alpha\geq0\right\}  $; the monoid algebra $\mathcal{P}%
:=\mathbb{Q}\left[  \mathbb{V}_{\geq0}\right]  $ of this submonoid is a
subalgebra of $\mathcal{R}$. If $\mathbb{V}=\mathbb{Z}$ (with the usual
order), then $\mathcal{P}$ and $\mathcal{R}$ become the standard polynomial
ring $\mathbb{Q}\left[  t\right]  $ and Laurent polynomial ring $\mathbb{Q}%
\left[  t,t^{-1}\right]  $, respectively; the general case is analogous in
many aspects. For this reason, we shall refer to the basis elements
$t^{\alpha}$ as the \emph{monomials}. When $\beta\in\mathbb{V}$ and
$a\in\mathcal{R}$, we define the $t^{\beta}$\emph{-coefficient} of $a$ to mean
the $t^{\beta}$-coefficient when $a$ is expanded in the basis $\left(
t^{\alpha}\right)  _{\alpha\in\mathbb{V}}$ of $\mathcal{R}$.

For any nonzero $a\in\mathcal{R}$, we define the \emph{order} of $a$ to be the
smallest $\beta\in\mathbb{V}$ such that the $t^{\beta}$-coefficient of $a$ is
nonzero. This order is an element of $\mathbb{V}$, and is denoted by
$\operatorname*{ord}a$. For example, if $\VV = \mathbb{Z}$, then $\operatorname*{ord}\left(  t^{2}%
-t^{3}+5t^{6}\right)  =2$. These orders have some
familiar properties (see \cite[arXiv version v5, Lemma 6.4]{GrinbergGEG}):

\begin{itemize}
\item A nonzero element $a\in\mathcal{R}$ belongs to $\mathcal{P}$ if and only
if $\operatorname*{ord}a\geq0$.

\item For any two nonzero elements $a,b\in\mathcal{R}$, we have $ab\neq0$ and
\begin{equation}
\operatorname*{ord}\left(  ab\right)  =\operatorname*{ord}%
a+\operatorname*{ord}b. \label{eq.ord.ab}%
\end{equation}
If $a+b$ is nonzero as well, then
\begin{equation}
\operatorname*{ord}\left(  a+b\right)  \geq\min\left\{  \operatorname*{ord}%
a,\operatorname*{ord}b\right\}  . \label{eq.ord.a+b}%
\end{equation}

\end{itemize}

The ring $\mathcal{R}$ is an integral domain (by the $ab\neq0$ property), and
thus has a fraction field $\mathcal{K}:=\operatorname*{Frac}\mathcal{R}$. We
extend the order function $\operatorname*{ord}:\mathcal{R}\setminus\left\{
0\right\}  \rightarrow\mathbb{V}$ to a function $\operatorname*{ord}%
:\mathcal{K}\setminus\left\{  0\right\}  \rightarrow\mathbb{V}$ by setting%
\[
\operatorname*{ord}\left(  f/g\right)  :=\operatorname*{ord}%
f-\operatorname*{ord}g\ \ \ \ \ \ \ \ \ \ \text{for all }f,g\in\mathcal{R}%
\setminus\left\{  0\right\}  .
\]
This is easily seen to be well-defined (the equality (\ref{eq.ord.ab}) shows
that $\operatorname*{ord}f-\operatorname*{ord}g$ depends only on $f/g$, not on
$f$ and $g$ specifically; and writing $f\in\mathcal{R}$ as $f/1$ shows that
this new function $\operatorname*{ord}$ extends the old $\operatorname*{ord}%
$). Furthermore we set $\operatorname*{ord}0:=\infty$ (where $\infty$ is
understood to be an element outside of $\mathbb{V}$ that is larger than each
element of $\mathbb{V}$ and satisfies $\beta+\infty=\infty+\beta=\infty$ for
all $\beta\in\mathbb{V}\cup\left\{  \infty\right\}  $). Thus,
$\operatorname*{ord}$ becomes a function from $\mathcal{K}$ to the semigroup
$\mathbb{V}\cup\left\{  \infty\right\}  $. It is easy to see that this
function $\operatorname*{ord}$ satisfies (\ref{eq.ord.ab}) and
(\ref{eq.ord.a+b}) for all $a,b\in\mathcal{K}$. This makes $\mathcal{K}$ into
a \emph{valued field} with valuation $\operatorname*{ord}$.

We let $\mathcal{O}$ denote the set of all $u\in\mathcal{K}$ satisfying
$\operatorname*{ord}u\geq0$ (including $0$). Then, $\mathcal{O}$ is a subring
of $\mathcal{K}$, called the \emph{valuation ring} of $\mathcal{K}$.
Equivalently, $\mathcal{O}$ can be described by%
\[
\mathcal{O}=\left\{  f/g\ \mid\ f\in\mathcal{P},\ g\in\mathcal{P}%
\setminus\left\{  0\right\}  \text{ with }\operatorname*{ord}g=0\right\}
\]
(since each fraction $f/g$ with $f\in\mathcal{R}$ and $g\in\mathcal{R}%
\setminus\left\{  0\right\}  $ can be made to satisfy $\operatorname*{ord}g=0$
by multiplying both its numerator and its denominator by an appropriate
monomial $t^{\alpha}$, and then it satisfies $\operatorname*{ord}\left(
f/g\right)  =\operatorname*{ord}f$, so that $f/g\in\mathcal{O}$ is equivalent
to $f\in\mathcal{P}$). Thus, $\mathcal{P}$ is a subring of $\mathcal{O}$. We
can view $\mathcal{O}$ as the localization of $\mathcal{P}$ at the
multiplicative set $\left\{  g\in\mathcal{P}\setminus\left\{  0\right\}
\ \mid\ \operatorname*{ord}g=0\right\}  $.

\begin{noncompile}
The set $\mathfrak{m}$ of all $u\in\mathcal{O}$ satisfying
$\operatorname*{ord}u>0$ is a maximal ideal of $\mathcal{O}$, and the quotient
ring $\mathcal{O}/\mathfrak{m}$ is canonically isomorphic to $\mathbb{Q}$. In fact,
\end{noncompile}

We define a $\mathbb{Q}$-linear map $\pi:\mathcal{P}\rightarrow\mathbb{Q}$
that sends each element $g\in\mathcal{P}$ to the $t^{0}$-coefficient of $g$.
This map $\pi$ is a $\mathbb{Q}$-algebra morphism (see \cite[arXiv version v5,
Lemma 6.11]{GrinbergGEG}), and satisfies $\pi\left(  t^{0}\right)  =1$ and
$\pi\left(  t^{\alpha}\right)  =0$ for all $\alpha>0$. Note that an element
$g\in\mathcal{P}$ satisfies $\pi\left(  g\right)  \neq0$ if and only if
$\operatorname*{ord}g=0$. Hence, this morphism $\pi$ extends uniquely to a
$\mathbb{Q}$-algebra morphism $\pi:\mathcal{O}\rightarrow\mathbb{Q}$ defined
by%
\[
\pi\left(  f/g\right)  :=\dfrac{\pi\left(  f\right)  }{\pi\left(  g\right)
}\ \ \ \ \ \ \ \ \ \ \text{for all }f,g\in\mathcal{P}\text{ with
}\operatorname*{ord}g=0.
\]
(Structurally, this is because $\mathcal{O}$ is the localization of
$\mathcal{P}$ at the multiplicative set $\left\{  g\in\mathcal{P}%
\setminus\left\{  0\right\}  \ \mid\ \operatorname*{ord}g=0\right\}  $, while
the morphism $\pi$ sends each element of this multiplicative set to a nonzero
rational number.)

Both morphisms $\pi$ (on $\mathcal{P}$ and on $\mathcal{O}$) can be viewed as
\textquotedblleft evaluation at $0$\textquotedblright\ (to be understood
literally when $\mathbb{V}=\mathbb{Z}$, and figuratively in the general case).
The whole setup forms the following commutative diagram:%
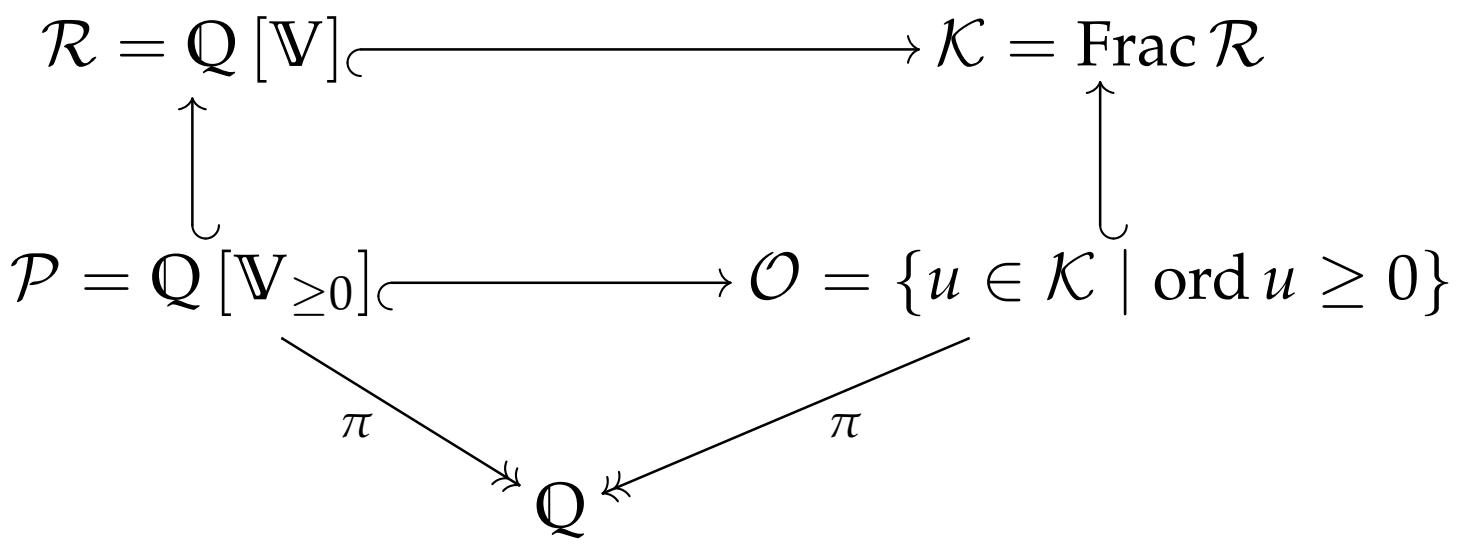
\[%
\xymatrix{
\R= \QQ\ive{\VV} \arinj[rr] & & \K= \operatorname{Frac}\R\\
\vphantom{\int^a_a} \Po= \QQ\ive{\VV_{\geq0}} \arinj[u] \arinj[rr] \arsurj
[dr]_{\pi} & &
\vphantom{\int^a_a} \Oo= \set{u \in\K\mid\operatorname{ord} u \geq0}
\arinj[u] \arsurj[dl]^{\pi}
\\
& \QQ}%
\]

Note that $\mathcal{O}$ is a local ring; its maximal ideal is
$\operatorname*{Ker}\pi=\left\{  u\in\mathcal{O}\ \mid\ \operatorname*{ord}%
u>0\right\}  $. Indeed, any $u\in\mathcal{O}$ with $\operatorname*{ord}u=0$ is
invertible in $\mathcal{O}$ (since it is invertible in $\mathcal{K}$ and its
inverse $u^{-1}$ belongs to $\mathcal{O}$ because $\operatorname*{ord}\left(
u^{-1}\right)  =-\underbrace{\operatorname*{ord}u}_{=0}=0$).

\section{\label{sec.pf1}Proof, Part 1: Constructing the Matrix $M$}

We first make a convention:

\begin{convention}
Without loss of generality, we assume that%
\begin{equation}
\phi_{e}\left(  0\right)  =0\ \ \ \ \ \ \ \ \ \ \text{for each }e\in E.
\label{eq.convphi0}%
\end{equation}
Indeed, for each $e\in E$, we can subtract the same amount from all values of
$\phi_{e}$ without endangering the discrete concavity of $\phi_{e}$ (since the
$c_{e}\left(  j\right)  $ stay the same) and without changing $\mathcal{M}%
_{\phi}$ (since all values $\Psi_{\phi}\left(  Y\right)  $ change by the exact
same amount we subtracted); thus, by subtracting $\phi_{e}\left(  0\right)  $
from all values of $\phi_{e}$, we can ensure that (\ref{eq.convphi0}) holds.
\end{convention}

We orient the tree $T$ so that the root $r$ sits at the top and all paths from
it flow downwards. Furthermore, we make the tree $T$ planar by arbitrarily
choosing a total order of the children of each vertex $v\in V$. This induces a
total order on the set of all leaves of $T$, namely the left-to-right order
(also known as depth-first traversal order\footnote{There are several ways to
traverse a tree depth-first (pre-order, post-order and in-order), but they all
agree in the order in which they traverse the leaves. This is the order we are
talking about.}): A leaf $x$ is smaller than another leaf $y$ if and only if
at the vertex $v$ where the paths $\left[  r\rightarrow x\right]  $ and
$\left[  r\rightarrow y\right]  $ diverge, the path $\left[  r\rightarrow
x\right]  $ goes to a smaller child of $v$ than the path $\left[  r\rightarrow
y\right]  $. In particular, the set $X$ (being a subset of this set of leaves)
is thus totally ordered by this left-to-right order.

Recall that for each vertex $v\in V$, the set of all descendants of $v$ is%
\[
X\left(  v\right)  :=\left\{  x\in X\ \mid\ v\in\left[  r\rightarrow x\right]
\right\}  .
\]
Now, for each $v\in V$, we shall define a square matrix
\[
M_{v}\in\mathcal{R}^{\left\vert X\left(  v\right)  \right\vert \times
\left\vert X\left(  v\right)  \right\vert }.
\]
We define this matrix $M_{v}$ by recursion on the maximum length of a
(directed) path from $v$ down to a leaf:

\begin{itemize}
\item If $v$ is a leaf in $X$, then $M_{v}:=\left(
\begin{array}
[c]{c}%
1
\end{array}
\right)  $.

\item If $v$ is a leaf not in $X$, then $M_{v}$ is the empty $0\times0$-matrix.

\item Otherwise, let $v_{1},v_{2},\ldots,v_{d}$ be the children of $v$ (from
left to right), and let $e_{i}$ be the edge joining $v$ with its child $v_{i}%
$. Define the block-diagonal matrix%
\[
D_{v}:=\operatorname*{diag}\left(  D_{e_{1}}M_{v_{1}},\ D_{e_{2}}M_{v_{2}%
},\ \ldots,\ D_{e_{d}}M_{v_{d}}\right)  ,
\]
where%
\[
D_{e_{i}}:=\operatorname*{diag}\left(  t^{c_{e_{i}}\left(  1\right)
},t^{c_{e_{i}}\left(  2\right)  },\ldots,t^{c_{e_{i}}\left(  \left\vert
X\left(  v_{i}\right)  \right\vert \right)  }\right)  \in\mathcal{R}%
^{\left\vert X\left(  v_{i}\right)  \right\vert \times\left\vert X\left(
v_{i}\right)  \right\vert }.
\]
Thus, $D_{v}$ is block-diagonal, with its $i$-th diagonal block obtained from
$M_{v_{i}}$ by scaling its rows by the respective monomials $t^{c_{e_{i}%
}\left(  1\right)  },t^{c_{e_{i}}\left(  2\right)  },\ldots,t^{c_{e_{i}%
}\left(  \left\vert X\left(  v_{i}\right)  \right\vert \right)  }$.

Let $U_{v}$ be the Vandermonde matrix $\left(  i^{j-1}\right)  _{1\leq
i,j\leq\left\vert X\left(  v\right)  \right\vert }\in\mathbb{Q}^{\left\vert
X\left(  v\right)  \right\vert \times\left\vert X\left(  v\right)  \right\vert
}$. This is a totally positive matrix (i.e., a matrix whose minors are all
positive)\footnote{This is a well-known fact, but let us sketch a proof: Each
minor of $U_{v}$ is an alternant evaluated on a strictly increasing list of
positive integers, and thus can be expressed as the Vandermonde determinant of
this list multiplied by a Schur polynomial of this list (by the classical
bi-alternant formula \cite[The Bi-Alternant Formula]{Stembridge-LR}). Hence,
this minor is positive (since both the Vandermonde determinant and the Schur
polynomial are positive). This proves the total positivity of $U_{v}$. Other
proofs can be found in
\url{https://mathoverflow.net/questions/284897/vandermonde-matrix-is-totally-positive}
and references therein.}. Now, we set
\[
M_{v}:=U_{v}D_{v}.
\]
This is well-defined for the following reason: Every descendant of $v$ is a
descendant of exactly one of the children $v_{1},v_{2},\ldots,v_{d}$ of $v$
(since $v$ is not a leaf). That is,
\begin{equation}
X\left(  v\right)  =\bigsqcup_{i=1}^{d}X\left(  v_{i}\right)  .
\label{eq.Xv=djun}%
\end{equation}
Thus,
\begin{equation}
\left\vert X\left(  v\right)  \right\vert =\sum_{i=1}^{d}\left\vert X\left(
v_{i}\right)  \right\vert . \label{eq.sizeXv=sum}%
\end{equation}
This shows that the square matrices $U_{v}$ and $D_{v}$ have the same size,
and hence their product $U_{v}D_{v}$ is well-defined.

\begin{noncompile}
(We call $U_{v}$ a \emph{mixer matrix}, since multiplying by it smears the
nonzero minors of $D_{v}$ along the rows; see the proof of Proposition
\ref{prop.2} for details.)
\end{noncompile}
\end{itemize}

As we recall, the set $X$ is totally ordered, and so is any of its subsets.

Furthermore, for any $v\in V$ and any $S\subseteq X$, define the element%
\begin{equation}
C_{v}\left(  S\right)  :=-\sum_{e\in E\text{ below }v}\phi_{e}\left(
\left\vert S\cap X\left(  e\right)  \right\vert \right)  \in\mathbb{V},
\label{eq.CvS=}%
\end{equation}
where \textquotedblleft$e\in E$ below $v$\textquotedblright\ means
\textquotedblleft$e\in E$ such that the path from the root $r$ to the top
endpoint of $e$ contains the vertex $v$\textquotedblright.

The following proposition will be crucial to our proof of Theorem
\ref{thm.main}:

\begin{proposition}
\label{prop.2}Let $v\in V$ be a vertex. Let $S$ and $I$ be two subsets of
$\left[  \left\vert X\left(  v\right)  \right\vert \right]  $ having the same
size. Then, the minor $\det\left(  \left(  M_{v}\right)  _{I}^{S}\right)  $ is
a nonzero element of $\mathcal{R}$ with nonnegative coefficients and with
order%
\[
\operatorname*{ord}\det\left(  \left(  M_{v}\right)  _{I}^{S}\right)
=C_{v}\left(  \rho_{X\left(  v\right)  }\left(  S\right)  \right)  .
\]

\end{proposition}

The proof will rely on the Cauchy--Binet identity as well as the following
easy formula for minors of a block-diagonal matrix:

\begin{lemma}
\label{lem.minor-block}Let $R$ be a commutative ring. Let $A\in R^{n\times n}$
be a block-diagonal matrix with diagonal blocks $A_{I_{1}}^{I_{1}},\ A_{I_{2}%
}^{I_{2}},\ \ldots,\ A_{I_{d}}^{I_{d}}$, where $I_{1},I_{2},\ldots,I_{d}$ are
integer intervals such that $I_{1}\sqcup I_{2}\sqcup\cdots\sqcup I_{d}=\left[
n\right]  $. Let $U$ and $V$ be two subsets of $\left[  n\right]  $ such that
$\left\vert U\right\vert =\left\vert V\right\vert $. Then:

\begin{enumerate}
\item[\textbf{(a)}] If $\left\vert U\cap I_{i}\right\vert =\left\vert V\cap
I_{i}\right\vert $ for all $i\in\left[  d\right]  $, then%
\[
\det\left(  A_{U}^{V}\right)  =\det\left(  A_{U\cap I_{1}}^{V\cap I_{1}%
}\right)  \cdot\det\left(  A_{U\cap I_{2}}^{V\cap I_{2}}\right)  \cdot
\cdots\cdot\det\left(  A_{U\cap I_{d}}^{V\cap I_{d}}\right)  .
\]

\item[\textbf{(b)}] If $\left\vert U\cap I_{i}\right\vert \neq\left\vert V\cap
I_{i}\right\vert $ for some $i\in\left[  d\right]  $, then $\det\left(
A_{U}^{V}\right)  =0$.
\end{enumerate}
\end{lemma}

\begin{proof}
[Proof of Lemma \ref{lem.minor-block}.]Let $n_{1},n_{2},\ldots,n_{d}$ be the
sizes of the intervals $I_{1},I_{2},\ldots,I_{d}$ (that is, $n_{i}:=\left\vert
I_{i}\right\vert $ for each $i\in\left[  d\right]  $). We WLOG assume that
these intervals are arranged from left to right: i.e., the smallest $n_{1}$
elements of $\left[  n\right]  $ form the interval $I_{1}$, the next-smallest
$n_{2}$ elements form $I_{2}$, and so on. (Otherwise, we can permute these
intervals without changing the claim of the lemma.) \medskip

\textbf{(a)} Assume that $\left\vert U\cap I_{i}\right\vert =\left\vert V\cap
I_{i}\right\vert $ for all $i\in\left[  d\right]  $. Then, the submatrix
$A_{U}^{V}$ is itself block-diagonal, with its diagonal blocks being the
square matrices $A_{U\cap I_{1}}^{V\cap I_{1}},\ \allowbreak A_{U\cap I_{2}%
}^{V\cap I_{2}},\ \ldots,\ \allowbreak A_{U\cap I_{d}}^{V\cap I_{d}}$. Hence,%
\[
\det\left(  A_{U}^{V}\right)  =\det\left(  A_{U\cap I_{1}}^{V\cap I_{1}%
}\right)  \cdot\det\left(  A_{U\cap I_{2}}^{V\cap I_{2}}\right)  \cdot
\cdots\cdot\det\left(  A_{U\cap I_{d}}^{V\cap I_{d}}\right)
\]
(since the determinant of a block-diagonal matrix equals the product of the
determinants of its diagonal blocks). This proves Lemma \ref{lem.minor-block}
\textbf{(a)}. \medskip

\textbf{(b)} Assume that $\left\vert U\cap I_{i}\right\vert \neq\left\vert
V\cap I_{i}\right\vert $ for some $i\in\left[  d\right]  $. Let $m$ be the
\textbf{smallest} such $i$. Then, $\left\vert U\cap I_{m}\right\vert
\neq\left\vert V\cap I_{m}\right\vert $, but%
\begin{equation}
\text{each }i<m\text{ satisfies }\left\vert U\cap I_{i}\right\vert =\left\vert
V\cap I_{i}\right\vert . \label{pf.lem.minor-block.b.min}%
\end{equation}

For each $i\in\left[  d\right]  $, we let $p_{i}:=\left\vert U\cap
I_{i}\right\vert $ and $q_{i}:=\left\vert V\cap I_{i}\right\vert $. Thus,
$p_{m}\neq q_{m}$ (since $\left\vert U\cap I_{m}\right\vert \neq\left\vert
V\cap I_{m}\right\vert $), whereas each $i<m$ satisfies $p_{i}=q_{i}$ (by
(\ref{pf.lem.minor-block.b.min})). The latter equality yields $p_{1}%
+p_{2}+\cdots+p_{m-1}=q_{1}+q_{2}+\cdots+q_{m-1}$.

We WLOG assume that $p_{m}\leq q_{m}$ (since otherwise, we can essentially
perform the same argument with rows replaced by columns and vice
versa\footnote{Or, to be more rigorous: If we swap $U$ with $V$ and replace
the matrix $A$ by its transpose, the claim of Lemma \ref{lem.minor-block}
\textbf{(b)} does not change, but the case $p_{m}\geq q_{m}$ turns into the
case $p_{m}\leq q_{m}$.}). Thus, $p_{m}<q_{m}$ (since $p_{m}\neq q_{m}$).
Hence,%
\begin{align*}
p_{1}+p_{2}+\cdots+p_{m}  &  =\underbrace{\left(  p_{1}+p_{2}+\cdots
+p_{m-1}\right)  }_{=q_{1}+q_{2}+\cdots+q_{m-1}}+\underbrace{p_{m}}_{<q_{m}}\\
&  <\left(  q_{1}+q_{2}+\cdots+q_{m-1}\right)  +q_{m}=q_{1}+q_{2}+\cdots
+q_{m}.
\end{align*}

\begin{noncompile}
Note that
\[
p_{1}+p_{2}+\cdots+p_{d}=\sum_{i=1}^{d}\underbrace{p_{i}}_{=\left\vert U\cap
I_{i}\right\vert }=\sum_{i=1}^{d}\left\vert U\cap I_{i}\right\vert =\left\vert
U\right\vert
\]
(since $U\subseteq\left[  n\right]  =I_{1}\sqcup I_{2}\sqcup\cdots\sqcup
I_{d}$) and likewise $q_{1}+q_{2}+\cdots+q_{d}=\left\vert V\right\vert $.
Hence, $p_{1}+p_{2}+\cdots+p_{d}=q_{1}+q_{2}+\cdots+q_{d}$ (since $\left\vert
U\right\vert =\left\vert V\right\vert $).
\end{noncompile}

Let $r:=q_{1}+q_{2}+\cdots+q_{m}$. Then, $r>p_{1}+p_{2}+\cdots+p_{m}$ (since
$p_{1}+p_{2}+\cdots+p_{m}<q_{1}+q_{2}+\cdots+q_{m}=r$).

Write the (equal-sized) subsets $U$ and $V$ of $\left[  n\right]  $ as
$U=\left\{  u_{1}<u_{2}<\cdots<u_{k}\right\}  $ and $V=\left\{  v_{1}%
<v_{2}<\cdots<v_{k}\right\}  $ with $k:=\left\vert U\right\vert =\left\vert
V\right\vert $. Write the matrix $A$ as $A=\left(  a_{i,j}\right)
_{i,j\in\left[  n\right]  }$. Then, $A_{U}^{V}=\left(  a_{u_{i},v_{j}}\right)
_{i,j\in\left[  k\right]  }$.

Now, let $i$ and $j$ be two elements of $\left[  k\right]  $ such that $i\geq
r$ and $j\leq r$. We shall show that $a_{u_{i},v_{j}}=0$.

Indeed, recall that the intervals $I_{1},I_{2},\ldots,I_{d}$ are disjoint and
ordered from left to right, and their union is $\left[  n\right]  $. Hence,
the intersections $U\cap I_{1},\ U\cap I_{2},\ \ldots,\ U\cap I_{d}$ are
likewise disjoint and ordered from left to right, and their union is $U$.
Consequently, the elements of the first $m$ of these intersections (that is,
of $U\cap I_{1},\ U\cap I_{2},\ \ldots,\ U\cap I_{m}$) are precisely the
$p_{1}+p_{2}+\cdots+p_{m}$ smallest elements of $U$ (since $p_{i}=\left\vert
U\cap I_{i}\right\vert $ for each $i$). Likewise, the elements of the $m$
intersections $V\cap I_{1},\ V\cap I_{2},\ \ldots,\ V\cap I_{m}$ are precisely
the $q_{1}+q_{2}+\cdots+q_{m}$ smallest elements of $V$.

But $i\geq r>p_{1}+p_{2}+\cdots+p_{m}$ shows that $u_{i}$ is not one of the
$p_{1}+p_{2}+\cdots+p_{m}$ smallest elements of $U$; therefore, $u_{i}$ cannot
belong to any of the $m$ intersections $U\cap I_{1},\ U\cap I_{2}%
,\ \ldots,\ U\cap I_{m}$ (since the previous paragraph shows that the elements
of these $m$ intersections are the $p_{1}+p_{2}+\cdots+p_{m}$ smallest
elements of $U$). But $u_{i}\in I_{x}$ for some $x\in\left[  d\right]  $
(since $u_{i}\in\left[  n\right]  =I_{1}\sqcup I_{2}\sqcup\cdots\sqcup I_{d}%
$). Consider this $x$. From $u_{i}\in U$ and $u_{i}\in I_{x}$, we obtain
$u_{i}\in U\cap I_{x}$. Therefore, $x>m$ (since $u_{i}$ cannot belong to any
of the $m$ intersections $U\cap I_{1},\ U\cap I_{2},\ \ldots,\ U\cap I_{m}$).

On the other hand, $j\leq r=q_{1}+q_{2}+\cdots+q_{m}$ shows that $v_{j}$ is
one of the $q_{1}+q_{2}+\cdots+q_{m}$ smallest elements of $V$; therefore,
$v_{j}$ belongs to one of the $m$ intersections $V\cap I_{1},\ V\cap
I_{2},\ \ldots,\ V\cap I_{m}$ (since we have shown that the elements of these
$m$ intersections are the $q_{1}+q_{2}+\cdots+q_{m}$ smallest elements of
$V$). In other words, $v_{j}\in V\cap I_{y}$ for some $y\leq m$. Consider this
$y$.

From $x>m\geq y$, we obtain $x\neq y$. Hence, $a_{r,s}=0$ for each $r\in
I_{x}$ and each $s\in I_{y}$ (since $A$ is a block-diagonal matrix with
diagonal blocks $A_{I_{1}}^{I_{1}},\ A_{I_{2}}^{I_{2}},\ \ldots,\ A_{I_{d}%
}^{I_{d}}$). Applying this to $r=u_{i}$ and $s=v_{j}$, we obtain
$a_{u_{i},v_{j}}=0$ (since $u_{i}\in U\cap I_{x}\subseteq I_{x}$ and $v_{j}\in
V\cap I_{y}\subseteq I_{y}$).

Forget that we fixed $i$ and $j$. We thus have shown that if $i$ and $j$ are
two elements of $\left[  k\right]  $ such that $i\geq r$ and $j\leq r$, then
$a_{u_{i},v_{j}}=0$. In other words, if $i\in\left[  r,k\right]  $ and
$j\in\left[  r\right]  $, then $a_{u_{i},v_{j}}=0$. Since
$\underbrace{\left\vert \left[  r,k\right]  \right\vert }_{=k-r+1}%
+\underbrace{\left\vert \left[  r\right]  \right\vert }_{=r}=\left(
k-r+1\right)  +r=k+1>k$, this entails that the determinant of the $k\times
k$-matrix $A_{U}^{V}=\left(  a_{u_{i},v_{j}}\right)  _{i,j\in\left[  k\right]
}$ is $\det\left(  A_{U}^{V}\right)  =0$ (by \cite[Exercise 6.47 \textbf{(a)}%
]{detnotes}, applied to $k$, $A_{U}^{V}$, $a_{u_{i},v_{j}}$, $\left[
r,k\right]  $ and $\left[  r\right]  $ instead of $n$, $A$, $a_{i,j}$, $P$ and
$Q$). This proves Lemma \ref{lem.minor-block} \textbf{(b)}.
\end{proof}


\begin{proof}
[Proof of Proposition \ref{prop.2}.]Induct on $v$ (more precisely: use strong
induction on the maximum length of a (directed) path from $v$ down to a leaf).
If $v$ is a leaf, then the claim is easy (there are no edges below $v$, and
the $0\times0$-matrix has determinant $1$). In the induction step, let $v\in
V$ have children $v_{1},v_{2},\ldots,v_{d}$ (from left to right), which are
joined to $v$ respectively by edges $e_{1},e_{2},\ldots,e_{d}$; assume (as
induction hypothesis) that Proposition \ref{prop.2} is already proved for each
of these children $v_{i}$ instead of $v$.

Every descendant of $v$ is a descendant of exactly one of the children
$v_{1},v_{2},\ldots,v_{d}$ of $v$ (since $v$ is not a leaf). That is,
$X\left(  v\right)  =\bigsqcup_{i=1}^{d}X\left(  v_{i}\right)  $.

Now, let
\[
k:=\left\vert S\right\vert =\left\vert I\right\vert .
\]
Let also
\[
m:=\left\vert X\left(  v\right)  \right\vert
\]
(so that $M_{v}$, $U_{v}$ and $D_{v}$ are $m\times m$-matrices) and%
\[
m_{i}:=\left\vert X\left(  v_{i}\right)  \right\vert
\ \ \ \ \ \ \ \ \ \ \text{for each }i\in\left[  d\right]  .
\]
Then the equality (\ref{eq.sizeXv=sum}) rewrites as $m=m_{1}+m_{2}%
+\cdots+m_{d}$. Thus we can break up the interval $\left[  m\right]  $ into
$d$ intervals
\[
I_{i}:=\left[  m_{1}+m_{2}+\cdots+m_{i-1}+1,\ m_{1}+m_{2}+\cdots+m_{i}\right]
\]
of respective sizes $m_{i}$ for $i\in\left[  d\right]  $. Set $s_{i}%
:=m_{1}+m_{2}+\cdots+m_{i-1}$, so that $I_{i}=\left[  s_{i}+1,\ s_{i}%
+m_{i}\right]  $. So we have $\left[  m\right]  =I_{1}\sqcup I_{2}\sqcup
\cdots\sqcup I_{d}$, and the $d$ intervals $I_{1},I_{2},\ldots,I_{d}$ are
arranged from left to right. Recall that $\rho_{X\left(  v\right)
}:[m]\longrightarrow X\left(  v\right)  $ is the unique order-preserving
bijection. Thus, for each $i\in\lbrack d]$, we have
\begin{equation}
\rho_{X\left(  v\right)  }\left(  I_{i}\right)  =X\left(  v_{i}\right)  ,
\label{pf.lem.minor-block.X=I}%
\end{equation}
because the left-to-right order puts all descendants of $v_{1}$ ahead of all
descendants of $v_{2}$ ahead of all descendants of $v_{3}$ and so on.

Since $M_{v}=U_{v}D_{v}$, we have%
\begin{align}
\det\left(  \left(  M_{v}\right)  _{I}^{S}\right)   &  =\det\left(  \left(
U_{v}D_{v}\right)  _{I}^{S}\right) \nonumber\\
&  =\sum_{\substack{J\subseteq\left[  m\right]  ;\\\left\vert J\right\vert
=k}}\det\left(  \left(  U_{v}\right)  _{I}^{J}\right)  \cdot\det\left(
\left(  D_{v}\right)  _{J}^{S}\right)  \label{pf.lem.minor-block.3}%
\end{align}
by the Cauchy--Binet formula (\cite[Corollary 7.182]{detnotes}). Set
\[
S_{i}:=\rho_{X\left(  v\right)  }\left(  S\right)  \cap X\left(  v_{i}\right)
\ \ \ \ \ \ \ \ \ \ \text{and}\ \ \ \ \ \ \ \ \ \ k_{i}:=\left\vert
S_{i}\right\vert
\]
for each $i\in\left[  d\right]  $. Note that $\rho_{X\left(  v\right)
}\left(  S\right)  \subseteq X\left(  v\right)  =\bigsqcup\limits_{i=1}%
^{d}X\left(  v_{i}\right)  $ (the equality is (\ref{eq.Xv=djun})), so that
\[
\rho_{X\left(  v\right)  }\left(  S\right)  =\rho_{X\left(  v\right)  }\left(
S\right)  \cap\left(  \bigsqcup_{i=1}^{d}X\left(  v_{i}\right)  \right)
=\bigsqcup_{i=1}^{d}\underbrace{\left(  \rho_{X\left(  v\right)  }\left(
S\right)  \cap X\left(  v_{i}\right)  \right)  }_{=S_{i}}=\bigsqcup_{i=1}%
^{d}S_{i}.
\]
Therefore, $\left\vert \rho_{X\left(  v\right)  }\left(  S\right)  \right\vert
=\sum_{i=1}^{d}\left\vert S_{i}\right\vert $. In other words,
\begin{equation}
k=\sum_{i=1}^{d}k_{i} \label{pf.lem.minor-block.k=ki}%
\end{equation}
(since the bijectivity of $\rho_{X\left(  v\right)  }$ yields $\left\vert
\rho_{X\left(  v\right)  }\left(  S\right)  \right\vert =\left\vert
S\right\vert =k$, and since $\left\vert S_{i}\right\vert =k_{i}$).
Furthermore, each $i\in\left[  d\right]  $ satisfies%
\begin{align}
S_{i}  &  =\rho_{X\left(  v\right)  }\left(  S\right)  \cap
\underbrace{X\left(  v_{i}\right)  }_{\substack{=\rho_{X\left(  v\right)
}\left(  I_{i}\right)  \\\text{(by (\ref{pf.lem.minor-block.X=I}))}%
}}\ \ \ \ \ \ \ \ \ \ \left(  \text{by the definition of }S_{i}\right)
\nonumber\\
&  =\rho_{X\left(  v\right)  }\left(  S\right)  \cap\rho_{X\left(  v\right)
}\left(  I_{i}\right) \nonumber\\
&  =\rho_{X\left(  v\right)  }\left(  S\cap I_{i}\right)
\ \ \ \ \ \ \ \ \ \ \left(  \text{since }\rho_{X\left(  v\right)  }\text{ is a
bijection}\right). \label{pf.lem.minor-block.SIi=Si1}%
\end{align}
Hence, $\left\vert S_{i}\right\vert =\left\vert \rho_{X\left(  v\right)
}\left(  S\cap I_{i}\right)  \right\vert =\left\vert S\cap I_{i}\right\vert $
(again since $\rho_{X\left(  v\right)  }$ is a bijection) and therefore%
\begin{align}
k_{i}  &  =\left\vert S_{i}\right\vert =\left\vert S\cap I_{i}\right\vert
\label{pf.lem.minor-block.SIi=Si2}\\
&  \leq\left\vert I_{i}\right\vert =m_{i}. \label{pf.lem.minor-block.SIi=Si3}%
\end{align}

If $Z$ is a set of integers, and if $r$ is an integer, then $Z+r$ shall denote
the set $\left\{  z+r\ \mid\ z\in Z\right\}  $, whereas $Z-r$ shall denote the
set $\left\{  z-r\ \mid\ z\in Z\right\}  $. These are shifted copies of the
set $Z$, and satisfy the obvious rules $\left(  Z+r\right)  -r=Z$ and $\left(
Z-r\right)  +r=Z$ and $\left\vert Z+r\right\vert =\left\vert Z\right\vert $
and $\left\vert Z-r\right\vert =\left\vert Z\right\vert $. In expressions such
as $S\cap I_{i}-s_{i}$, the shift is applied to the intersection $(S\cap
I_{i})$.

Furthermore, we observe that each $i\in\left[  d\right]  $ and $r\in I_{i}$
satisfy%
\begin{equation}
\rho_{X\left(  v_{i}\right)  }\left(  r-s_{i}\right)  =\rho_{X\left(
v\right)  }\left(  r\right)  \label{pf.lem.minor-block.rho-Vi}%
\end{equation}
(because the left-to-right order on $X\left(  v\right)  $ puts the $m_{i}$
elements of $X\left(  v_{i}\right)  $ past the $m_{1}+m_{2}+\cdots
+m_{i-1}=s_{i}$ elements of $X\left(  v_{1}\right)  \cup X\left(
v_{2}\right)  \cup\cdots\cup X\left(  v_{i-1}\right)  $ but ahead of the
elements of $X\left(  v_{i+1}\right)  \cup X\left(  v_{i+2}\right)  \cup
\cdots\cup X\left(  v_{d}\right)  $). Thus, for each $i\in\left[  d\right]  $,
we have%
\begin{equation}
\rho_{X\left(  v_{i}\right)  }\left(  S\cap I_{i}-s_{i}\right)  =\rho
_{X\left(  v\right)  }\left(  S\cap I_{i}\right)  =S_{i}
\label{pf.lem.minor-block.SIi=Si4}%
\end{equation}
(by (\ref{pf.lem.minor-block.SIi=Si1})).

Now, the $m\times m$-matrix $D_{v}$ is block-diagonal with $d$ diagonal blocks
(by its definition), and its $i$-th diagonal block has size $\left\vert
X\left(  v_{i}\right)  \right\vert =m_{i}=\left\vert I_{i}\right\vert $; thus,
its diagonal blocks are $\left(  D_{v}\right)  _{I_{1}}^{I_{1}},\ \left(
D_{v}\right)  _{I_{2}}^{I_{2}},\ \ldots,\ \left(  D_{v}\right)  _{I_{d}%
}^{I_{d}}$. Hence, we can apply Lemma \ref{lem.minor-block} to $R=\mathcal{R}$
and $n=m$ and $A=D_{v}$. In particular, Lemma \ref{lem.minor-block}
\textbf{(b)} shows that a $k$-element subset $J$ of $\left[  m\right]  $ will
always satisfy $\det((D_{v})_{J}^{S})=0$ as soon as we have $\left\vert J\cap
I_{i}\right\vert \neq\left\vert S\cap I_{i}\right\vert $ for some $i\in\left[
d\right]  $. In other words, $\det((D_{v})_{J}^{S})=0$ unless $\left\vert
J\cap I_{i}\right\vert =\left\vert S\cap I_{i}\right\vert $ for all
$i\in\left[  d\right]  $. In view of (\ref{pf.lem.minor-block.SIi=Si2}), we
can rewrite this as follows: $\det((D_{v})_{J}^{S})=0$ unless $\left\vert
J\cap I_{i}\right\vert =k_{i}$ for all $i\in\lbrack d]$. Hence, on the
right-hand side of (\ref{pf.lem.minor-block.3}), all the addends for which the
subset $J$ does not satisfy $\left\vert J\cap I_{i}\right\vert =k_{i}$ for all
$i\in\lbrack d]$ are $0$. Removing all these vanishing addends, we obtain%
\begin{align}
\det\left(  \left(  M_{v}\right)  _{I}^{S}\right)   &  =\sum
_{\substack{J\subseteq\left[  m\right]  ;\\\left\vert J\right\vert
=k;\\\left\vert J\cap I_{i}\right\vert =k_{i}\text{ for all }i\in\left[
d\right]  }}\det\left(  \left(  U_{v}\right)  _{I}^{J}\right)  \cdot
\det\left(  \left(  D_{v}\right)  _{J}^{S}\right) \nonumber\\
&  =\sum_{\substack{J\subseteq\left[  m\right]  ;\\\left\vert J\cap
I_{i}\right\vert =k_{i}\text{ for all }i\in\left[  d\right]  }}\det\left(
\left(  U_{v}\right)  _{I}^{J}\right)  \cdot\det\left(  \left(  D_{v}\right)
_{J}^{S}\right)  \label{pf.lem.minor-block.3b}%
\end{align}
(here, we removed the condition \textquotedblleft$\left\vert J\right\vert
=k$\textquotedblright\ under the summation sign, since it follows from the
condition \textquotedblleft$\left\vert J\cap I_{i}\right\vert =k_{i}$ for all
$i\in\left[  d\right]  $\textquotedblright: indeed, if $J$ satisfies
$\left\vert J\cap I_{i}\right\vert =k_{i}$ for all $i\in\left[  d\right]  $,
then%
\[
J=J\cap\underbrace{\left[  m\right]  }_{=I_{1}\sqcup I_{2}\sqcup\cdots\sqcup
I_{d}}=J\cap\left(  I_{1}\sqcup I_{2}\sqcup\cdots\sqcup I_{d}\right)  =\left(
J\cap I_{1}\right)  \sqcup\left(  J\cap I_{2}\right)  \sqcup\cdots
\sqcup\left(  J\cap I_{d}\right)
\]
and therefore%
\[
\left\vert J\right\vert =\left\vert J\cap I_{1}\right\vert +\left\vert J\cap
I_{2}\right\vert +\cdots+\left\vert J\cap I_{d}\right\vert =\sum_{i=1}%
^{d}\underbrace{\left\vert J\cap I_{i}\right\vert }_{=k_{i}}=\sum_{i=1}%
^{d}k_{i}=k\ \ \ \ \ \ \ \ \ \ \left(  \text{by (\ref{pf.lem.minor-block.k=ki}%
)}\right)  ,
\]
as desired).

The sum in (\ref{pf.lem.minor-block.3b}) is nonempty: Since $0\leq k_{i}\leq
m_{i}$ for every $i$ (by (\ref{pf.lem.minor-block.SIi=Si3})), there is at
least one subset $J\subseteq\lbrack m]$ satisfying $\left\vert J\cap
I_{i}\right\vert =k_{i}$ for all $i\in\left[  d\right]  $ (for example, we can
take $J=\bigcup_{i=1}^{d}\left[  s_{i}+1,\ s_{i}+k_{i}\right]  $).

Now, fix any such subset $J$. Thus, for all $i\in\left[  d\right]  $, we have
$\left\vert J\cap I_{i}\right\vert =k_{i}=\left\vert S\cap I_{i}\right\vert $
(by (\ref{pf.lem.minor-block.SIi=Si2})). Hence, Lemma \ref{lem.minor-block}
\textbf{(a)} yields
\begin{equation}
\det\left(  (D_{v})_{J}^{S}\right)  =\prod_{i=1}^{d}\det\left(  (D_{v})_{J\cap
I_{i}}^{S\cap I_{i}}\right)  . \label{pf.lem.minor-block.4}%
\end{equation}

For each $i\in\left[  d\right]  $, the $i$-th diagonal block of the
block-diagonal matrix $D_{v}$ is $D_{e_{i}}M_{v_{i}}$; furthermore, it starts
in row $s_{i}+1$ (since the previous diagonal blocks have sizes $m_{1}%
,m_{2},\ldots,m_{i-1}$, respectively, which total to $m_{1}+m_{2}%
+\cdots+m_{i-1}=s_{i}$), so that it occupies the intersection of the rows
numbered $s_{i}+1,\ s_{i}+2,\ \ldots,\ s_{i}+m_{i}$ and the columns numbered
$s_{i}+1,\ s_{i}+2,\ \ldots,\ s_{i}+m_{i}$. Hence,
\[
\left(  D_{v}\right)  _{J\cap I_{i}}^{S\cap I_{i}}=\left(  D_{e_{i}}M_{v_{i}%
}\right)  _{J\cap I_{i}-s_{i}}^{S\cap I_{i}-s_{i}}%
\]
and therefore%
\begin{align}
\det\left(  \left(  D_{v}\right)  _{J\cap I_{i}}^{S\cap I_{i}}\right)   &
=\det\left(  \left(  D_{e_{i}}M_{v_{i}}\right)  _{J\cap I_{i}-s_{i}}^{S\cap
I_{i}-s_{i}}\right) \nonumber\\
&  =\left(  \prod_{j\in J\cap I_{i}-s_{i}}t^{c_{e_{i}}\left(  j\right)
}\right)  \det\left(  \left(  M_{v_{i}}\right)  _{J\cap I_{i}-s_{i}}^{S\cap
I_{i}-s_{i}}\right)  \label{pf.lem.minor-block.4b}%
\end{align}
(indeed, $D_{e_{i}}$ is a diagonal matrix with diagonal entries $t^{c_{e_{i}%
}\left(  1\right)  },t^{c_{e_{i}}\left(  2\right)  },\ldots,t^{c_{e_{i}%
}\left(  m_{i}\right)  }$; thus the matrix $D_{e_{i}}M_{v_{i}}$ is just
$M_{v_{i}}$ with its rows scaled by $t^{c_{e_{i}}\left(  1\right)
},t^{c_{e_{i}}\left(  2\right)  },\ldots,t^{c_{e_{i}}\left(  m_{i}\right)  }$;
therefore its submatrix $\left(  D_{e_{i}}M_{v_{i}}\right)  _{J\cap
I_{i}-s_{i}}^{S\cap I_{i}-s_{i}}$ is just $\left(  M_{v_{i}}\right)  _{J\cap
I_{i}-s_{i}}^{S\cap I_{i}-s_{i}}$ with its rows scaled by $t^{c_{e_{i}}\left(
j\right)  }$ for $j\in J\cap I_{i}-s_{i}$; and such row-scaling operations
simply multiply the determinant by the factors used to scale the rows). Thus,
(\ref{pf.lem.minor-block.4}) rewrites as%
\begin{equation}
\det\left(  \left(  D_{v}\right)  _{J}^{S}\right)  =\prod_{i=1}^{d}\left(
\left(  \prod_{j\in J\cap I_{i}-s_{i}}t^{c_{e_{i}}\left(  j\right)  }\right)
\det\left(  \left(  M_{v_{i}}\right)  _{J\cap I_{i}-s_{i}}^{S\cap I_{i}-s_{i}%
}\right)  \right)  . \label{pf.lem.minor-block.4c}%
\end{equation}

By the induction hypothesis, each determinant $\det\left(  \left(  M_{v_{i}%
}\right)  _{J\cap I_{i}-s_{i}}^{S\cap I_{i}-s_{i}}\right)  $ is a nonzero
element of $\mathcal{R}$ with nonnegative coefficients and with order%
\begin{equation}
\operatorname*{ord}\det\left(  \left(  M_{v_{i}}\right)  _{J\cap I_{i}-s_{i}%
}^{S\cap I_{i}-s_{i}}\right)  =C_{v_{i}}\left(  \rho_{X\left(  v_{i}\right)
}\left(  S\cap I_{i}-s_{i}\right)  \right)  . \label{pf.lem.minor-block.ord1}%
\end{equation}
Hence, the whole product
\[
\prod_{i=1}^{d}\left(  \left(  \prod_{j\in J\cap I_{i}-s_{i}}t^{c_{e_{i}%
}\left(  j\right)  }\right)  \det\left(  \left(  M_{v_{i}}\right)  _{J\cap
I_{i}-s_{i}}^{S\cap I_{i}-s_{i}}\right)  \right)
\]
is also nonzero (since $\mathcal{R}$ is an integral domain) and has
nonnegative coefficients (since nonnegativity of coefficients is preserved
under multiplication, and since multiplication by $t^{\alpha}$ simply shifts
all monomials $t^{\beta}$ to $t^{\alpha+\beta}$), and its order is%
\begin{align*}
&  \operatorname*{ord}\prod_{i=1}^{d}\left(  \left(  \prod_{j\in J\cap
I_{i}-s_{i}}t^{c_{e_{i}}\left(  j\right)  }\right)  \det\left(  \left(
M_{v_{i}}\right)  _{J\cap I_{i}-s_{i}}^{S\cap I_{i}-s_{i}}\right)  \right) \\
&  =\sum_{i=1}^{d}\left(  \sum_{j\in J\cap I_{i}-s_{i}}c_{e_{i}}\left(
j\right)  +\operatorname*{ord}\det\left(  \left(  M_{v_{i}}\right)  _{J\cap
I_{i}-s_{i}}^{S\cap I_{i}-s_{i}}\right)  \right) \\
&  \ \ \ \ \ \ \ \ \ \ \ \ \ \ \ \ \ \ \ \ \left(
\begin{array}
[c]{c}%
\text{since }\operatorname*{ord}\left(  ab\right)  =\operatorname*{ord}%
a+\operatorname*{ord}b\text{ for all }a,b\in\mathcal{R},\\
\text{and }\operatorname*{ord}\left(  t^{\alpha}\right)  =\alpha \text{ for all }\alpha\in\mathbb{V}
\end{array}
\right) \\
&  =\sum_{i=1}^{d}\left(  \sum_{j\in J\cap I_{i}-s_{i}}c_{e_{i}}\left(
j\right)  +C_{v_{i}}\left(  \rho_{X\left(  v_{i}\right)  }\left(  S\cap
I_{i}-s_{i}\right)  \right)  \right)  \ \ \ \ \ \ \ \ \ \ \left(  \text{by
(\ref{pf.lem.minor-block.ord1})}\right) \\
&  =\sum_{i=1}^{d}\left(  C_{v_{i}}\left(  \rho_{X\left(  v_{i}\right)
}\left(  S\cap I_{i}-s_{i}\right)  \right)  +\sum_{j\in J\cap I_{i}-s_{i}%
}c_{e_{i}}\left(  j\right)  \right) \\
&  =\sum_{i=1}^{d}\left(  C_{v_{i}}\left(  S_{i}\right)  +\sum_{j\in J\cap
I_{i}-s_{i}}c_{e_{i}}\left(  j\right)  \right)
\end{align*}
(since (\ref{pf.lem.minor-block.SIi=Si4}) yields $\rho_{X\left(  v_{i}\right)
}\left(  S\cap I_{i}-s_{i}\right)  =S_{i}$ for each $i\in\left[  d\right]  $).

In view of (\ref{pf.lem.minor-block.4c}), we can rewrite this as follows: The
determinant $\det\left(  \left(  D_{v}\right)  _{J}^{S}\right)  $ is nonzero
and has nonnegative coefficients, and its order is
\begin{equation}
\operatorname*{ord}\det\left(  \left(  D_{v}\right)  _{J}^{S}\right)
=\sum_{i=1}^{d}\left(  C_{v_{i}}\left(  S_{i}\right)  +\sum_{j\in J\cap
I_{i}-s_{i}}c_{e_{i}}\left(  j\right)  \right)  .
\label{pf.lem.minor-block.ord3}%
\end{equation}

Furthermore, the number $\det\left(  \left(  U_{v}\right)  _{I}^{J}\right)  $
is positive (since the matrix $U_{v}$ is totally positive), so the properties
of the element $\det\left(  \left(  D_{v}\right)  _{J}^{S}\right)  $ we just
stated (nonzeroness, nonnegative coefficients, and order) remain valid if we
multiply it by $\det\left(  \left(  U_{v}\right)  _{I}^{J}\right)  $. That is,
the product $\det\left(  \left(  U_{v}\right)  _{I}^{J}\right)  \cdot
\det\left(  \left(  D_{v}\right)  _{J}^{S}\right)  $ is nonzero and has
nonnegative coefficients, and its order is%
\begin{align}
&  \operatorname*{ord}\left(  \det\left(  \left(  U_{v}\right)  _{I}%
^{J}\right)  \cdot\det\left(  \left(  D_{v}\right)  _{J}^{S}\right)  \right)
\nonumber\\
&  =\sum_{i=1}^{d}\left(  C_{v_{i}}\left(  S_{i}\right)  +\sum_{j\in J\cap
I_{i}-s_{i}}c_{e_{i}}\left(  j\right)  \right)  .
\label{pf.lem.minor-block.ord4}%
\end{align}

Forget that we fixed $J$. So we have proved that for each subset $J$ of
$\left[  m\right]  $ that satisfies $\left\vert J\cap I_{i}\right\vert =k_{i}$
for all $i\in\left[  d\right]  $, the product $\det\left(  \left(
U_{v}\right)  _{I}^{J}\right)  \cdot\det\left(  \left(  D_{v}\right)  _{J}%
^{S}\right)  $ is nonzero and has nonnegative coefficients and its order is
given by (\ref{pf.lem.minor-block.ord4}).

In particular, all the addends $\det\left(  \left(  U_{v}\right)  _{I}%
^{J}\right)  \cdot\det\left(  \left(  D_{v}\right)  _{J}^{S}\right)  $ on the
right-hand side of (\ref{pf.lem.minor-block.3b}) are nonzero and have
nonnegative coefficients. Hence, so does their sum (since this sum is
nonempty, as we saw above). Therefore, (\ref{pf.lem.minor-block.3b}) shows
that the element $\det\left(  \left(  M_{v}\right)  _{I}^{S}\right)  $ is
nonzero and has nonnegative coefficients. In order to complete the induction
step, it remains to show that its order is $\operatorname*{ord}\det\left(
\left(  M_{v}\right)  _{I}^{S}\right)  =C_{v}\left(  \rho_{X\left(  v\right)
}\left(  S\right)  \right)  $.

To do so, we observe a general fact: If $\left(  a_{q}\right)  _{q\in Q}$ is a
nonempty finite family of nonzero elements of $\mathcal{R}$, then%
\[
\operatorname*{ord}\left(  \sum_{q\in Q}a_{q}\right)  \geq\min\limits_{q\in
Q}\operatorname*{ord}(a_{q}),
\]
since every monomial $t^{\alpha}$ occurring in the sum $\sum_{q\in Q}a_{q}$
must already occur in at least one addend $a_{q}$. Moreover, if all $a_{q}$
have nonnegative coefficients, then no cancellation can occur in this sum, so
the sum is nonzero and has order%
\[
\operatorname*{ord}\left(  \sum_{q\in Q}a_{q}\right)  =\min\limits_{q\in
Q}\operatorname*{ord}(a_{q}).
\]
Applying this to the sum on the right-hand side of
(\ref{pf.lem.minor-block.3b}) (whose addends, as we have seen above, are
nonzero and have nonnegative coefficients), we obtain%
\begin{align*}
&  \operatorname*{ord}\left(  \sum_{\substack{J\subseteq\left[  m\right]
;\\\left\vert J\cap I_{i}\right\vert =k_{i}\text{ for all }i\in\left[
d\right]  }}\det\left(  \left(  U_{v}\right)  _{I}^{J}\right)  \cdot
\det\left(  \left(  D_{v}\right)  _{J}^{S}\right)  \right) \\
&  =\min\limits_{\substack{J\subseteq\left[  m\right]  ;\\\left\vert J\cap
I_{i}\right\vert =k_{i}\text{ for all }i\in\left[  d\right]  }%
}\operatorname*{ord}\left(  \det\left(  \left(  U_{v}\right)  _{I}^{J}\right)
\cdot\det\left(  \left(  D_{v}\right)  _{J}^{S}\right)  \right)  .
\end{align*}
In view of (\ref{pf.lem.minor-block.3b}), this rewrites as%
\begin{align}
&  \operatorname*{ord}\det\left(  \left(  M_{v}\right)  _{I}^{S}\right)
\nonumber\\
&  =\min\limits_{\substack{J\subseteq\left[  m\right]  ;\\\left\vert J\cap
I_{i}\right\vert =k_{i}\text{ for all }i\in\left[  d\right]  }%
}\operatorname*{ord}\left(  \det\left(  \left(  U_{v}\right)  _{I}^{J}\right)
\cdot\det\left(  \left(  D_{v}\right)  _{J}^{S}\right)  \right) \nonumber\\
&  =\min\limits_{\substack{J\subseteq\left[  m\right]  ;\\\left\vert J\cap
I_{i}\right\vert =k_{i}\text{ for all }i\in\left[  d\right]  }}\sum_{i=1}%
^{d}\left(  C_{v_{i}}\left(  S_{i}\right)  +\sum_{j\in J\cap I_{i}-s_{i}%
}c_{e_{i}}\left(  j\right)  \right)
\ \ \ \ \ \ \ \ \ \ \label{pf.lem.minor-block.min1}%
\end{align}
(by (\ref{pf.lem.minor-block.ord4})).

However, the subsets $J\subseteq\left[  m\right]  $ that satisfy $\left\vert
J\cap I_{i}\right\vert =k_{i}$ for all $i\in\left[  d\right]  $ are in
bijection with the $d$-tuples $\left(  J_{1},J_{2},\ldots,J_{d}\right)  $ of
subsets $J_{i}\subseteq\lbrack m_{i}]$ satisfying $\left\vert J_{i}\right\vert
=k_{i}$ for all $i\in\left[  d\right]  $: This bijection sends each of the
former subsets $J$ to the $d$-tuple $\left(  J_{1},J_{2},\ldots,J_{d}\right)
$ given by $J_{i}:=J\cap I_{i}-s_{i}$, whereas the inverse bijection takes any
given $d$-tuple $(J_{1},J_{2},\ldots,J_{d})$ to the subset $\bigcup_{i=1}%
^{d}\left(  J_{i}+s_{i}\right)  $ of $\left[  m\right]  $. We can therefore
reindex the minimum (\ref{pf.lem.minor-block.min1}) using $(J_{1},J_{2}%
,\ldots,J_{d})$ instead of $J$, and thus rewrite
(\ref{pf.lem.minor-block.min1}) as
\begin{align}
\operatorname*{ord}\det\left(  \left(  M_{v}\right)  _{I}^{S}\right)   &
=\min\limits_{\substack{J_{i}\subseteq\left[  m_{i}\right]  \text{
with}\\\left\vert J_{i}\right\vert =k_{i}\text{ for each }i\in\left[
d\right]  }}\sum_{i=1}^{d}\left(  C_{v_{i}}\left(  S_{i}\right)  +\sum_{j\in
J_{i}}c_{e_{i}}\left(  j\right)  \right) \nonumber\\
&  =\sum_{i=1}^{d}\ \ \min\limits_{\substack{J_{i}\subseteq\left[
m_{i}\right]  \text{ with}\\\left\vert J_{i}\right\vert =k_{i}}}\left(
C_{v_{i}}\left(  S_{i}\right)  +\sum_{j\in J_{i}}c_{e_{i}}\left(  j\right)
\right) \nonumber\\
&  =\sum_{i=1}^{d}\Big(C_{v_{i}}\left(  S_{i}\right)  +\min
\limits_{\substack{J_{i}\subseteq\left[  m_{i}\right]  \text{ with}%
\\\left\vert J_{i}\right\vert =k_{i}}}\sum_{j\in J_{i}}c_{e_{i}}\left(
j\right)  \Big). \label{pf.lem.minor-block.7}%
\end{align}
But (\ref{eq.c-inc}) ensures that, for each $i\in\left[  d\right]  $, the
sequence $c_{e_{i}}(1),c_{e_{i}}(2),\ldots,c_{e_{i}}(m_{i})$ is weakly
increasing (and is empty if $m_{i}=0$). Therefore, the smallest possible sum
of $k_{i}$ terms at distinct positions in this sequence is obtained by summing
its first $k_{i}$ elements. In other words, for each $i\in\left[  d\right]  $,
we have%
\begin{align*}
\min\limits_{\substack{J_{i}\subseteq\left[  m_{i}\right]  \text{
with}\\\left\vert J_{i}\right\vert =k_{i}}}\sum_{j\in J_{i}}c_{e_{i}}\left(
j\right)   &  =\sum_{j=1}^{k_{i}}\underbrace{c_{e_{i}}\left(  j\right)
}_{\substack{=\phi_{e_{i}}\left(  j-1\right)  -\phi_{e_{i}}\left(  j\right)
\\\text{(by the definition of }c_{e_{i}}\left(  j\right)  \text{)}}%
}=\sum_{j=1}^{k_{i}}\left(  \phi_{e_{i}}\left(  j-1\right)  -\phi_{e_{i}%
}\left(  j\right)  \right) \\
&  =\phi_{e_{i}}\left(  0\right)  -\phi_{e_{i}}\left(  k_{i}\right)
\ \ \ \ \ \ \ \ \ \ \left(  \text{by the telescope principle}\right) \\
&  =-\phi_{e_{i}}\left(  k_{i}\right)  \ \ \ \ \ \ \ \ \ \ \left(  \text{since
(\ref{eq.convphi0}) yields }\phi_{e_{i}}\left(  0\right)  =0\right)  .
\end{align*}
Hence, (\ref{pf.lem.minor-block.7}) rewrites as%
\begin{equation}
\operatorname*{ord}\det\left(  \left(  M_{v}\right)  _{I}^{S}\right)
=\sum_{i=1}^{d}\left(  C_{v_{i}}\left(  S_{i}\right)  -\phi_{e_{i}}\left(
k_{i}\right)  \right)  . \label{pf.lem.minor-block.9}%
\end{equation}
It remains to show that the right-hand side of this equality equals
$C_{v}\left(  \rho_{X\left(  v\right)  }\left(  S\right)  \right)  $.

First, we observe that each $i\in\left[  d\right]  $ satisfies $X\left(
e_{i}\right)  =X\left(  v_{i}\right)  $ (since a path from the root $r$
contains the vertex $v_{i}$ if and only if it contains the edge $e_{i}$; there
is no way to reach $v_{i}$ without using the edge $e_{i}$) and therefore%
\[
\rho_{X\left(  v\right)  }\left(  S\right)  \cap X\left(  e_{i}\right)
=\rho_{X\left(  v\right)  }\left(  S\right)  \cap X\left(  v_{i}\right)
=S_{i}%
\]
(by the definition of $S_{i}$), so that%
\begin{equation}
\left\vert \rho_{X\left(  v\right)  }\left(  S\right)  \cap X\left(
e_{i}\right)  \right\vert =\left\vert S_{i}\right\vert =k_{i}.
\label{pf.lem.minor-block.10a}%
\end{equation}
Furthermore, for each $i\in\left[  d\right]  $, if $e\in E$ is an edge below
$v_{i}$, then $X\left(  e\right)  \subseteq X\left(  v_{i}\right)  $ and thus
$X\left(  e\right)  =X\left(  v_{i}\right)  \cap X\left(  e\right)  $, so that%
\begin{align}
\rho_{X\left(  v\right)  }\left(  S\right)  \cap X\left(  e\right)   &
=\underbrace{\rho_{X\left(  v\right)  }\left(  S\right)  \cap X\left(
v_{i}\right)  }_{=S_{i}}\cap\,X\left(  e\right) \nonumber\\
&  =S_{i}\cap X\left(  e\right)  . \label{pf.lem.minor-block.10b}%
\end{align}

Now, the edges $e\in E$ below $v$ are precisely the $d$ edges $e_{1}%
,e_{2},\ldots,e_{d}$ as well as the edges $e\in E$ below $v_{1},v_{2}%
,\ldots,v_{d}$. But the definition (\ref{eq.CvS=}) of $C_{v}\left(
\rho_{X\left(  v\right)  }\left(  S\right)  \right)  $ rewrites as%
\begin{align*}
C_{v}\left(  \rho_{X\left(  v\right)  }\left(  S\right)  \right)   &
=-\sum_{e\in E\text{ below }v}\phi_{e}\left(  \left\vert \rho_{X\left(
v\right)  }\left(  S\right)  \cap X\left(  e\right)  \right\vert \right) \\
&  =-\sum_{i=1}^{d}\phi_{e_{i}}\left(  \left\vert \rho_{X\left(  v\right)
}\left(  S\right)  \cap X\left(  e_{i}\right)  \right\vert \right) \\
&  \ \ \ \ \ \ \ \ \ \ -\sum_{i=1}^{d}\ \ \sum_{e\in E\text{ below }v_{i}}%
\phi_{e}\left(  \left\vert \rho_{X\left(  v\right)  }\left(  S\right)  \cap
X\left(  e\right)  \right\vert \right) \\
&  \ \ \ \ \ \ \ \ \ \ \ \ \ \ \ \ \ \ \ \ \left(
\begin{array}
[c]{c}%
\text{by the description of the edges }e\in E\text{ below }v\\
\text{in the preceding sentence}%
\end{array}
\right) \\
&  =-\sum_{i=1}^{d}\phi_{e_{i}}\left(  k_{i}\right)  -\sum_{i=1}^{d}%
\ \ \sum_{e\in E\text{ below }v_{i}}\phi_{e}\left(  \left\vert S_{i}\cap
X\left(  e\right)  \right\vert \right) \\
&  \ \ \ \ \ \ \ \ \ \ \left(  \text{by (\ref{pf.lem.minor-block.10a}) and
(\ref{pf.lem.minor-block.10b})}\right) \\
&  =\sum_{i=1}^{d}\underbrace{\left(  -\sum_{e\in E\text{ below }v_{i}}%
\phi_{e}\left(  \left\vert S_{i}\cap X\left(  e\right)  \right\vert \right)
\right)  }_{\substack{=C_{v_{i}}\left(  S_{i}\right)  \\\text{(by the
definition of }C_{v_{i}}\left(  S_{i}\right)  \text{)}}}-\sum_{i=1}^{d}%
\phi_{e_{i}}\left(  k_{i}\right) \\
&  =\sum_{i=1}^{d}C_{v_{i}}\left(  S_{i}\right)  -\sum_{i=1}^{d}\phi_{e_{i}%
}\left(  k_{i}\right)  =\sum_{i=1}^{d}\left(  C_{v_{i}}\left(  S_{i}\right)
-\phi_{e_{i}}\left(  k_{i}\right)  \right)  .
\end{align*}
Comparing this with (\ref{pf.lem.minor-block.9}), we finally obtain%
\[
\operatorname*{ord}\det\left(  \left(  M_{v}\right)  _{I}^{S}\right)
=C_{v}\left(  \rho_{X\left(  v\right)  }\left(  S\right)  \right)  .
\]
As we have already shown that $\det\left(  \left(  M_{v}\right)  _{I}%
^{S}\right)  $ is nonzero and has nonnegative coefficients, this completes the
induction, so Proposition \ref{prop.2} is proved.
\end{proof}

\section{\label{sec.pf2}Proof, Part 2: PLU Decomposition over Valuation Rings}

Our next ingredient is a version of PLU decomposition for matrices over
$\mathcal{K}$:

\begin{proposition}
\label{prop.PLU}Let $M\in\mathcal{K}^{n\times n}$ be an invertible $n\times
n$-matrix over the field $\mathcal{K}$. Then, there exist an invertible
lower-triangular matrix $L\in\mathcal{K}^{n\times n}$, an upper-unitriangular
matrix $U\in\mathcal{O}^{n\times n}$ with entries in $\mathcal{O}$, and a
permutation matrix $P\in\mathbb{Z}^{n\times n}$ such that $LM=UP$.
\end{proposition}

When $\mathbb{V}=\left\{  0\right\}  $, this really is the PLU decomposition
from linear algebra. We shall prove Proposition \ref{prop.PLU} through a
generalization to rectangular matrices, which resembles row echelon form
without the \textquotedblleft everything to the left of a pivot is
$0$\textquotedblright\ property:

\begin{proposition}
\label{prop.PLU-rect}We will use the notation $A_{i,j}$ for the $\left(
i,j\right)  $-th entry of any matrix $A$. Let $M\in\mathcal{K}^{m\times n}$ be
an $m\times n$-matrix whose rows are $\mathcal{K}$-linearly independent. Then,
there exist an invertible lower-triangular matrix $L\in\mathcal{K}^{m\times
m}$ and $m$ distinct elements $j_{1},j_{2},\ldots,j_{m}$ of $\left[  n\right]
$ such that%
\[
LM\in\mathcal{O}^{m\times n}%
\]
and%
\begin{equation}
\left(  LM\right)  _{i,j_{i}}=1\ \ \ \ \ \ \ \ \ \ \text{for each }i\in\left[
m\right]  \label{eq.prop.PLU-rect.g1}%
\end{equation}
and%
\begin{equation}
\left(  LM\right)  _{i,j_{h}}=0\ \ \ \ \ \ \ \ \ \ \text{for each }%
i,h\in\left[  m\right]  \text{ with }h<i. \label{eq.prop.PLU-rect.g2}%
\end{equation}

\end{proposition}

\begin{proof}
[Proof of Proposition \ref{prop.PLU-rect}.]A \textit{lower row operation}
shall mean one of the following transformations of a matrix:

\begin{itemize}
\item scaling a row by a nonzero element of $\mathcal{K}$;

\item adding a scalar multiple of the $h$-th row to the $i$-th row, where
$h<i$. (The scalar factor can be any element of $\mathcal{K}$.)
\end{itemize}

Each lower row operation replaces a given matrix $A$ by $LA$, where $L$ is an
invertible lower-triangular matrix over $\mathcal{K}$. Thus, any matrix
obtained from $M$ by a sequence of lower row operations has the form $LM$,
where $L$ is an invertible lower-triangular matrix over $\mathcal{K}$ (since a
product of invertible lower-triangular matrices is again invertible and
lower-triangular). (The converse is also true, although we shall not need it.)

We say that a matrix $A\in\mathcal{K}^{m\times n}$ is \textit{half-echelon} if
it belongs to $\mathcal{O}^{m\times n}$ (that is, all its entries lie in
$\mathcal{O}$) and there are $m$ distinct elements $j_{1},j_{2},\ldots,j_{m}$
of $\left[  n\right]  $ such that

\begin{enumerate}
\item we have $A_{i,j_{i}}=1$ for each $i\in\left[  m\right]  $, and

\item we have $A_{i,j_{h}}=0$ for each $i,h\in\left[  m\right]  $ with $h<i$.
\end{enumerate}

\noindent In this case, we shall say that $j_{1},j_{2},\ldots,j_{m}$ are the
\textit{pivot positions} of $A$.

Thus, Proposition \ref{prop.PLU-rect} claims that there exists an invertible
lower-triangular matrix $L\in\mathcal{K}^{m\times m}$ such that the matrix
$LM$ is half-echelon.

Hence, in order to prove Proposition \ref{prop.PLU-rect}, it suffices to show
that%
\begin{align}
&  \text{the matrix }M\text{ can be transformed into a half-echelon
matrix}\nonumber\\
&  \text{using lower row operations.} \label{pf.prop.PLU-rect.goal2}%
\end{align}
This will yield the claim of Proposition \ref{prop.PLU-rect}, since (as we
said) lower row operations turn $M$ into $LM$ for an invertible
lower-triangular matrix $L\in\mathcal{K}^{m\times m}$.

We shall prove (\ref{pf.prop.PLU-rect.goal2}) by induction on $m$. The base
case ($m=0$) is obvious, since the $0\times n$-matrix is already half-echelon.
We now come to the induction step from $m-1$ to $m$. So we fix a positive
integer $m$ and consider an $m\times n$-matrix $M\in\mathcal{K}^{m\times n}$
with $\mathcal{K}$-linearly independent rows. Then, the first $m-1$ rows of
$M$ are $\mathcal{K}$-linearly independent as well, and form an $\left(
m-1\right)  \times n$-matrix. Applying our induction hypothesis to the latter
matrix, we transform it into a half-echelon matrix using lower row operations.
Applying the same lower row operations to the full matrix $M$, we obtain an
$m\times n$-matrix $N$ whose first $m-1$ rows form a half-echelon matrix. Let
$j_{1},j_{2},\ldots,j_{m-1}$ be the pivot positions of this matrix. Thus,%
\begin{equation}
N_{i,k}\in\mathcal{O}\ \ \ \ \ \ \ \ \ \ \text{for all }i\in\left[
m-1\right]  \text{ and }k\in\left[  n\right]  , \label{pf.prop.PLU-rect.NO}%
\end{equation}
and%
\begin{equation}
N_{i,j_{i}}=1\ \ \ \ \ \ \ \ \ \ \text{for each }i\in\left[  m-1\right]  ,
\label{pf.prop.PLU-rect.N1}%
\end{equation}
and%
\begin{equation}
N_{i,j_{h}}=0\ \ \ \ \ \ \ \ \ \ \text{for each }i,h\in\left[  m-1\right]
\text{ with }h<i. \label{pf.prop.PLU-rect.N2}%
\end{equation}

Now, we transform $N$ as follows: For each $i\in\left[  m-1\right]  $ (in
increasing order, i.e., starting at $i=1$ and going until $i=m-1$), we
subtract $N_{m,j_{i}}$ times the $i$-th row of $N$ from the $m$-th row of $N$.
These subtractions are done successively, i.e., the $i$-th subtraction is
applied to the matrix $N$ that has already undergone the previous $i-1$
subtractions. Each of these subtractions is a lower row operation (since
$i<m$), and has the effect of changing the $\left(  m,j_{i}\right)  $-th entry
of $N$ to $0$ (because we are subtracting $N_{m,j_{i}}\cdot
\underbrace{N_{i,j_{i}}}_{\substack{=1\\\text{(by (\ref{pf.prop.PLU-rect.N1}%
))}}}=N_{m,j_{i}}$ from it), while the $\left(  m,j_{h}\right)  $-th entries
of $N$ for all $h<i$ remain unchanged (since we are subtracting $N_{m,j_{i}%
}\cdot\underbrace{N_{i,j_{h}}}_{\substack{=0\\\text{(by
(\ref{pf.prop.PLU-rect.N2}))}}}=0$ from them). Thus, after the first
subtraction, the $\left(  m,j_{1}\right)  $-th entry of $N$ is $0$; then,
after the second subtraction, the $\left(  m,j_{1}\right)  $-th and $\left(
m,j_{2}\right)  $-nd entries are $0$; and so on. Thus, after all these $m-1$
subtractions, the matrix $N$ has the property that its $\left(  m,j_{h}%
\right)  $-th entries for all $h\in\left[  m-1\right]  $ are $0$. That is, we
have%
\begin{equation}
N_{m,j_{h}}=0\ \ \ \ \ \ \ \ \ \ \text{for all }h\in\left[  m-1\right]  .
\label{pf.prop.PLU-rect.N3}%
\end{equation}

The remaining entries of the $m$-th row of $N$ can still be nonzero, and in
fact at least one of them will be nonzero, since the rows of $N$ are
$\mathcal{K}$-linearly independent (because $N$ is obtained from $M$ by lower
row operations, and such operations cannot destroy the $\mathcal{K}$-linear
independence of the rows). In other words, there exists at least one
$k\in\left[  n\right]  \setminus\left\{  j_{1},j_{2},\ldots,j_{m-1}\right\}  $
such that $N_{m,k}\neq0$. Among all such $k$, we pick one for which
$\operatorname*{ord}N_{m,k}$ is minimal, and denote it by $j_{m}$. Thus,
$j_{m}$ is an element of $\left[  n\right]  $ distinct from $j_{1}%
,j_{2},\ldots,j_{m-1}$ satisfying $N_{m,j_{m}}\neq0$ and%
\begin{equation}
\operatorname*{ord}N_{m,j_{m}}\leq\operatorname*{ord}N_{m,\ell}
\label{pf.prop.PLU-rect.Nmin}%
\end{equation}
for all $\ell\in\left[  n\right]  \setminus\left\{  j_{1},j_{2},\ldots
,j_{m-1}\right\}  $ such  that $N_{m,\ell}\neq0$. This inequality
(\ref{pf.prop.PLU-rect.Nmin}) also holds when $N_{m,\ell}=0$, since we defined
$\operatorname*{ord}0$ as $\infty$.

Now, scale the $m$-th row of $N$ by $\left(  N_{m,j_{m}}\right)  ^{-1}$. This
is again a lower row operation, and has the effect that all nonzero entries
$N_{m,\ell}$ in the $m$-th row of $N$ are changed to $\dfrac{N_{m,\ell}%
}{N_{m,j_{m}}}$, which is an element of $\mathcal{O}$ because
\[
\operatorname*{ord}\dfrac{N_{m,\ell}}{N_{m,j_{m}}}=\operatorname*{ord}%
N_{m,\ell}-\operatorname*{ord}N_{m,j_{m}}\geq0\ \ \ \ \ \ \ \ \ \ \left(
\text{by (\ref{pf.prop.PLU-rect.Nmin})}\right)  .
\]
Thus, all nonzero entries in the $m$-th row of $N$ (after our scaling
operation) belong to $\mathcal{O}$. Of course, the zero entries belong to
$\mathcal{O}$ as well, and thus all entries in the $m$-th row of $N$ belong to
$\mathcal{O}$. In other words,%
\begin{equation}
N_{m,k}\in\mathcal{O}\ \ \ \ \ \ \ \ \ \ \text{for all }k\in\left[  n\right]
. \label{pf.prop.PLU-rect.N4}%
\end{equation}
Furthermore,%
\begin{equation}
N_{m,j_{m}}=1, \label{pf.prop.PLU-rect.N5}%
\end{equation}
since the last thing we have done was scaling the $m$-th row of $N$ by
$\left(  N_{m,j_{m}}\right)  ^{-1}$.

Note that the lower row operations that we have applied to $N$ have only
changed the $m$-th row of $N$. Thus, the relations (\ref{pf.prop.PLU-rect.NO}%
), (\ref{pf.prop.PLU-rect.N1}) and (\ref{pf.prop.PLU-rect.N2}) still hold for
the matrix $N$ after these operations. Moreover, the last of these row
operations was a scaling operation, which clearly left any zero entry
unchanged; thus, the equality (\ref{pf.prop.PLU-rect.N3}) still holds for the
matrix $N$ after the last row operation. So the matrix $N$ after all our row
operations satisfies (\ref{pf.prop.PLU-rect.NO}), (\ref{pf.prop.PLU-rect.N1}),
(\ref{pf.prop.PLU-rect.N2}), (\ref{pf.prop.PLU-rect.N3}),
(\ref{pf.prop.PLU-rect.N4}) and (\ref{pf.prop.PLU-rect.N5}). Therefore, it
satisfies%
\[
N_{i,k}\in\mathcal{O}\ \ \ \ \ \ \ \ \ \ \text{for all }i\in\left[  m\right]
\text{ and }k\in\left[  n\right]
\]
(by (\ref{pf.prop.PLU-rect.NO}) and (\ref{pf.prop.PLU-rect.N4})), and%
\[
N_{i,j_{i}}=1\ \ \ \ \ \ \ \ \ \ \text{for each }i\in\left[  m\right]
\]
(by (\ref{pf.prop.PLU-rect.N1}) and (\ref{pf.prop.PLU-rect.N5})), and%
\[
N_{i,j_{h}}=0\ \ \ \ \ \ \ \ \ \ \text{for each }i,h\in\left[  m\right]
\text{ with }h<i
\]
(by (\ref{pf.prop.PLU-rect.N2}) and (\ref{pf.prop.PLU-rect.N3})). In other
words, the matrix $N$ is half-echelon.

But $N$ was obtained from $M$ by a sequence of lower row operations. Hence, we
have shown that the matrix $M$ can be transformed into a half-echelon matrix
(namely, $N$) using lower row operations. This proves
(\ref{pf.prop.PLU-rect.goal2}), completing our induction; thus Proposition
\ref{prop.PLU-rect} is proved.
\end{proof}

\begin{proof}
[Proof of Proposition \ref{prop.PLU}.]We will use the notation $A_{i,j}$ for
the $\left(  i,j\right)  $-th entry of any matrix $A$. The matrix $M$ is
invertible, so its rows are $\mathcal{K}$-linearly independent. Hence,
Proposition \ref{prop.PLU-rect} (applied to $m=n$) yields that there exist an
invertible lower-triangular matrix $L\in\mathcal{K}^{n\times n}$ and $n$
distinct elements $j_{1},j_{2},\ldots,j_{n}$ of $\left[  n\right]  $ such that%
\begin{equation}
LM\in\mathcal{O}^{n\times n} \label{pf.prop.PLU.LMO}%
\end{equation}
and%
\begin{equation}
\left(  LM\right)  _{i,j_{i}}=1\ \ \ \ \ \ \ \ \ \ \text{for each }i\in\left[
n\right]  \label{pf.prop.PLU.LM1}%
\end{equation}
and%
\begin{equation}
\left(  LM\right)  _{i,j_{h}}=0\ \ \ \ \ \ \ \ \ \ \text{for each }%
i,h\in\left[  n\right]  \text{ with }h<i. \label{pf.prop.PLU.LM2}%
\end{equation}

Consider this $L$ and these elements $j_{1},j_{2},\ldots,j_{n}$. Since
$j_{1},j_{2},\ldots,j_{n}$ are $n$ distinct elements of $\left[  n\right]  $,
they must be precisely the numbers $1,2,\ldots,n$ listed in some order; in
other words, they must be the images $\sigma\left(  1\right)  ,\sigma\left(
2\right)  ,\ldots,\sigma\left(  n\right)  $ of $1,2,\ldots,n$ under some
permutation $\sigma\in S_{n}$. Consider this $\sigma$. Let $Q\in
\mathbb{Z}^{n\times n}$ be the permutation matrix whose $\left(  i,j\right)
$-th entry is $1$ when $i=\sigma\left(  j\right)  $ and is $0$ otherwise.
Then, for any $i,h\in\left[  n\right]  $ and any $n\times n$-matrix $A$, we
have%
\begin{equation}
\left(  AQ\right)  _{i,h}=A_{i,\sigma\left(  h\right)  }=A_{i,j_{h}}
\label{pf.prop.PLU.AQ}%
\end{equation}
(since $\sigma\left(  h\right)  =j_{h}$ by the definition of $\sigma$).

Set $P:=Q^{-1}$. Thus, $P$ is again a permutation matrix (since the inverse of
a permutation matrix is a permutation matrix).

Let us denote the matrix $LMQ$ by $U$. Thus, $U=LMQ$, so that
\[
LM=UQ^{-1}=UP\ \ \ \ \ \ \ \ \ \ \left(  \text{since }Q^{-1}=P\right)  .
\]

Moreover, $U=LMQ=\left(  LM\right)  Q\in\mathcal{O}^{n\times n}$ (since
$LM\in\mathcal{O}^{n\times n}$ and $Q\in\mathbb{Z}^{n\times n}\subseteq
\mathcal{O}^{n\times n}$). Moreover, for all $i,h\in\left[  n\right]  $, we
have%
\begin{align}
U_{i,h}  &  =\left(  LMQ\right)  _{i,h}\ \ \ \ \ \ \ \ \ \ \left(  \text{since
}U=LMQ\right) \nonumber\\
&  =\left(  LM\right)  _{i,j_{h}}\ \ \ \ \ \ \ \ \ \ \left(  \text{by
(\ref{pf.prop.PLU.AQ}), applied to }A=LM\right)  . \label{pf.prop.PLU.Uih}%
\end{align}
Hence, for each $i,h\in\left[  n\right]  $ with $h<i$, we have $U_{i,h}%
=\left(  LM\right)  _{i,j_{h}}=0$ by (\ref{pf.prop.PLU.LM2}). This shows that
the matrix $U$ is upper-triangular. Furthermore, for each $i\in\left[
n\right]  $, we can apply (\ref{pf.prop.PLU.Uih}) to $h=i$ and obtain
$U_{i,i}=\left(  LM\right)  _{i,j_{i}}=1$ by (\ref{pf.prop.PLU.LM1}). That is,
all diagonal entries of $U$ are $1$. Thus, the upper-triangular matrix $U$ is upper-unitriangular.

So we have found an invertible lower-triangular matrix $L\in\mathcal{K}%
^{n\times n}$, an upper-unitriangular matrix $U\in\mathcal{O}^{n\times n}$
with entries in $\mathcal{O}$, and a permutation matrix $P\in\mathbb{Z}%
^{n\times n}$ such that $LM=UP$. This proves Proposition \ref{prop.PLU}.
\end{proof}

\begin{noncompile}
The general proof is fairly similar to the way classical PLU decomposition
over a field is proved by Gaussian elimination: The rows are processed in
order (from top to bottom), creating a pivot in each row after using the
previously created pivots to clean out the corresponding positions using row
operations (specifically, the kind of row operations that either scale a row
by a nonzero element of $\mathcal{K}$ or add a multiple of a previous row to
the current row; such operations are given by left multiplication by
lower-triangular matrices). The pivot must be chosen to be a nonzero entry
with minimum order; thus, dividing by this entry will make it $1$ and carry
all other entries of its row into $\mathcal{O}$. Such an entry exists at every
step because the matrix is invertible. Ordering the columns by their pivot
order gives the required upper-unitriangular matrix. The most convenient
\end{noncompile}

\begin{remark}
More generally (and with the same proofs), Proposition \ref{prop.PLU-rect} and
Proposition \ref{prop.PLU} hold whenever $\mathcal{K}$ is any valued field and
$\mathcal{O}$ its valuation ring.
\end{remark}

We will use a slightly modified version of Proposition \ref{prop.PLU} that adds
a nonnegativity statement (this one really requiring $\mathcal{K}$ to be what
it is, not an arbitrary valued field). To state this, we introduce another definition:

The \emph{lowest-degree coefficient} of any nonzero element $u\in\mathcal{K}$
is defined to be the nonzero rational number $\pi\left(
t^{-\operatorname*{ord}u}u\right)  $ (this is well-defined because
$\operatorname*{ord}\left(  t^{-\operatorname*{ord}u}u\right)
=-\operatorname*{ord}u+\operatorname*{ord}u=0$ and thus
$t^{-\operatorname*{ord}u}u\in\mathcal{O}$ with $\pi\left(
t^{-\operatorname*{ord}u}u\right)  \neq0$). For $u\in\mathcal{R}$, this is
just the $t^{\operatorname*{ord}u}$-coefficient of $u$. It is easy to see that
the lowest-degree coefficient is a multiplicative function on $\mathcal{K}%
\setminus\left\{  0\right\}  $: For any nonzero $u,v\in\mathcal{K}$, the
lowest-degree coefficient of $uv$ is the product of the lowest-degree
coefficients of $u$ and $v$.

Now, the version of Proposition \ref{prop.PLU} we need is the following:

\begin{corollary}
\label{cor.LMB}Let $M\in\mathcal{K}^{n\times n}$ be an invertible $n\times
n$-matrix over the field $\mathcal{K}$. Then, there exist an invertible
lower-triangular matrix $L\in\mathcal{K}^{n\times n}$ and an invertible matrix
$B\in\mathcal{O}^{n\times n}$ (invertible over $\mathcal{O}$) such that $LM=B$
and such that the lowest-degree coefficients of all leading principal minors
$\det\left(  L_{\left[  k\right]  }^{\left[  k\right]  }\right)  $ are nonnegative.
\end{corollary}

\begin{proof}
Proposition \ref{prop.PLU} shows that there exist an invertible
lower-triangular matrix $L\in\mathcal{K}^{n\times n}$, an upper-unitriangular
matrix $U\in\mathcal{O}^{n\times n}$ with entries in $\mathcal{O}$, and a
permutation matrix $P\in\mathbb{Z}^{n\times n}$ such that $LM=UP$. Consider
these $L$, $U$ and $P$. From $U\in\mathcal{O}^{n\times n}$ and $P\in
\mathbb{Z}^{n\times n}\subseteq\mathcal{O}^{n\times n}$, we obtain
$UP\in\mathcal{O}^{n\times n}$. Furthermore, this matrix $UP\in\mathcal{O}%
^{n\times n}$ is invertible over $\mathcal{O}$ (since $U$ and $P$
are\footnote{Indeed, any unitriangular matrix is invertible, and any
permutation matrix is invertible.}).

Set $B:=LM$. Then, $B=LM=UP\in\mathcal{O}^{n\times n}$ is invertible over
$\mathcal{O}$ (as we just saw), and we have $LM=B$. However, there is still no
guarantee that the lowest-degree coefficients of all leading principal minors
$\det\left(  L_{\left[  k\right]  }^{\left[  k\right]  }\right)  $ are nonnegative.

We shall now ensure this by slightly modifying $L$ and $B$. Namely, we scale
some of the rows of $L$ and of $B$ by $-1$ to ensure that the lowest-degree
coefficients of all leading principal minors $\det\left(  L_{\left[  k\right]
}^{\left[  k\right]  }\right)  $ are nonnegative. (The details are as follows:
The $0\times0$-minor $\det\left(  L_{\left[  0\right]  }^{\left[  0\right]
}\right)  =1$ is already nonnegative at the outset. Next, we iterate over all
$i\in\left[  n\right]  $ from smallest to largest; for each $i$, we scale the
$i$-th rows of $L$ and of $B$ by $-1$ if the lowest-degree coefficient of
$\det\left(  L_{\left[  i\right]  }^{\left[  i\right]  }\right)  $ is
negative. After each such scaling, the lowest-degree coefficient of
$\det\left(  L_{\left[  i\right]  }^{\left[  i\right]  }\right)  $ is $\geq0$,
whereas all smaller leading principal minors of $L$ stay unchanged. At the end
of the process, the lowest-degree coefficients of all the leading principal
minors $\det\left(  L_{\left[  k\right]  }^{\left[  k\right]  }\right)  $ are
nonnegative.) Note that the equality $B=LM$ stays valid throughout this
process (because each time we scaled a row of $L$ by $-1$, we also did the
same to the corresponding row of $B$), and the matrices $L\in\mathcal{K}%
^{n\times n}$ and $B\in\mathcal{O}^{n\times n}$ remain invertible (since
scaling a row by $-1$ does not affect the invertibility of a matrix). (The
equality $LM=UP$ need no longer hold, but we don't need it any more.)

Thus, at the end, we have found an invertible lower-triangular matrix
$L\in\mathcal{K}^{n\times n}$ and an invertible matrix $B\in\mathcal{O}%
^{n\times n}$ (invertible over $\mathcal{O}$) such that $LM=B$ and such that
the lowest-degree coefficients of all leading principal minors $\det\left(
L_{\left[  k\right]  }^{\left[  k\right]  }\right)  $ are nonnegative. This
proves Corollary \ref{cor.LMB}.
\end{proof}

We can now prove Theorem \ref{thm.main}:

\begin{proof}
[Proof of Theorem \ref{thm.main}.]Let $n=\left\vert X\right\vert $, and let
$M$ be the $n\times n$-matrix $M_{r}$ constructed in Section \ref{sec.pf1}. We
use the left-to-right order on $X$ (again, see Section \ref{sec.pf1}). Note
that $X\left(  r\right)  =X$, since any path from $r$ uses the vertex $r$.
Thus, $\left\vert X\left(  r\right)  \right\vert =\left\vert X\right\vert =n$
and $M_{r}=M$. Hence, Proposition \ref{prop.2} (applied to $v=r$)
shows that if $S$ and $I$ are two subsets of $\left[  n\right]  $ having the
same size, then the minor $\det\left(  M_{I}^{S}\right)  $ is a nonzero
element of $\mathcal{R}$ with nonnegative coefficients and with order%
\begin{align}
&  \operatorname*{ord}\det\left(  M_{I}^{S}\right) \nonumber\\
&  =C_{r}\left(  \rho_{X}(S)\right) \nonumber\\
&  =-\sum_{e\in E}\phi_{e}\left(  \left\vert \rho_{X}(S)\cap X\left(
e\right)  \right\vert \right)  \ \ \ \ \ \ \ \ \ \ \left(  \text{by
(\ref{eq.CvS=}), since each edge }e\in E\text{ is below }r\right) \nonumber\\
&  =-\Psi_{\phi}\left(  \rho_{X}(S)\right)  \ \ \ \ \ \ \ \ \ \ \left(
\text{by the definition of }\Psi_{\phi}\right)  . \label{pf.thm.main.3}%
\end{align}

Of course, $M=M_{r}\in\mathcal{R}^{n\times n}\subseteq\mathcal{K}^{n\times n}$
is invertible over $\mathcal{K}$ (since each minor $\det\left(  M_{I}%
^{S}\right)  $ is nonzero, as we just said, so in particular $\det M\neq0$).
Thus, Corollary \ref{cor.LMB} shows that there exist an invertible
lower-triangular matrix $L\in\mathcal{K}^{n\times n}$ and an invertible matrix
$B\in\mathcal{O}^{n\times n}$ (invertible over $\mathcal{O}$) such that $LM=B$
and such that the lowest-degree coefficients of all leading principal minors
$\det\left(  L_{\left[  k\right]  }^{\left[  k\right]  }\right)  $ are
nonnegative. Consider these $L$ and $B$.

The $\mathbb{Q}$-algebra morphism $\pi:\mathcal{O}\rightarrow\mathbb{Q}$
induces a $\mathbb{Q}$-algebra morphism $\pi^{n\times n}:\mathcal{O}^{n\times
n}\rightarrow\mathbb{Q}^{n\times n}$ that applies $\pi$ to each entry of the
matrix. Then, the matrix
\[
A:=\pi^{n\times n}\left(  B\right)  \in\mathbb{Q}^{n\times n}%
\]
is invertible over $\mathbb{Q}$ (since $B$ is invertible over $\mathcal{O}$,
and since algebra morphisms preserve invertibility). We shall now show that
this matrix $A$ satisfies the claims of Theorem \ref{thm.main}.

Fix an integer $k$ with $0\leq k\leq n$ (the claims are vacuous for $k>n$).
Let $Y$ be a $k$-element subset of $X$, and set $S:=\rho_{X}^{-1}%
(Y)\subseteq\left[  n\right]  $. Since $\rho_{X}$ is a bijection, we thus have
$\left\vert S\right\vert =\left\vert Y\right\vert =k$ and $\rho_{X}(S)=Y$.
From $LM=B$, we see that $B=LM$ and thus%
\begin{align}
\det\left(  B_{\left[  k\right]  }^{S}\right)   &  =\det\left(  \left(
LM\right)  _{\left[  k\right]  }^{S}\right) \nonumber\\
&  =\sum_{\substack{Z\subseteq\left[  n\right]  ;\\\left\vert Z\right\vert
=k}}\det\left(  L_{\left[  k\right]  }^{Z}\right)  \cdot\det\left(  M_{Z}%
^{S}\right)  \label{pf.thm.main.4}%
\end{align}
(by the Cauchy--Binet formula). However, since the matrix $L$ is
lower-triangular, each $k$-element subset $Z\subseteq\left[  n\right]  $
distinct from $\left[  k\right]  $ satisfies $\det\left(  L_{\left[  k\right]
}^{Z}\right)  =0$ (since $Z\neq\left[  k\right]  $ entails that the largest
element of $Z$ is $>k$, and therefore the $k$-th column of the submatrix
$L_{\left[  k\right]  }^{Z}$ is $0$). Hence, in the sum on the right-hand side
of (\ref{pf.thm.main.4}), all the addends with $Z\neq\left[  k\right]  $
vanish; only the addend for $Z=\left[  k\right]  $ remains. Consequently,
(\ref{pf.thm.main.4}) simplifies to
\begin{equation}
\det\left(  B_{\left[  k\right]  }^{S}\right)  =\det\left(  L_{\left[
k\right]  }^{\left[  k\right]  }\right)  \cdot\det\left(  M_{\left[  k\right]
}^{S}\right)  . \label{pf.thm.main.5}%
\end{equation}
Thus,%
\begin{align}
\operatorname*{ord}\det\left(  B_{\left[  k\right]  }^{S}\right)   &
=\operatorname*{ord}\left(  \det\left(  L_{\left[  k\right]  }^{\left[
k\right]  }\right)  \cdot\det\left(  M_{\left[  k\right]  }^{S}\right)
\right) \nonumber\\
&  =\operatorname*{ord}\det\left(  L_{\left[  k\right]  }^{\left[  k\right]
}\right)  +\operatorname*{ord}\det\left(  M_{\left[  k\right]  }^{S}\right)  .
\label{pf.thm.main.6}%
\end{align}

Forget that we fixed $Y$. Thus we have proved (\ref{pf.thm.main.6}) for each
$k$-element subset $Y$ of $X$, where $S$ denotes $\rho_{X}^{-1}\left(
Y\right)  $. Note that $Y$ and $S$ determine one another, since $\rho_{X}$ is
a bijection.

We have $B\in\mathcal{O}^{n\times n}$; thus, all $k$-element subsets $Y$ of
$X$ satisfy
\begin{equation}
\operatorname*{ord}\det\left(  B_{\left[  k\right]  }^{S}\right)  \geq0.
\label{pf.thm.main.8}%
\end{equation}
Furthermore, each $Y$ satisfies
\begin{equation}
\det\left(  A_{\left[  k\right]  }^{S}\right)  =\pi\left(  \det\left(
B_{\left[  k\right]  }^{S}\right)  \right)  \label{pf.thm.main.7b}%
\end{equation}
(since $A=\pi^{n\times n}\left(  B\right)  $), so that we have the logical
equivalences%
\begin{align}
\left(  \det\left(  A_{\left[  k\right]  }^{S}\right)  =0\right)  \  &
\Longleftrightarrow\ \left(  \pi\left(  \det\left(  B_{\left[  k\right]  }%
^{S}\right)  \right)  =0\right) \nonumber\\
&  \Longleftrightarrow\ \left(  \operatorname*{ord}\det\left(  B_{\left[
k\right]  }^{S}\right)  >0\right)  \label{pf.thm.main.7}%
\end{align}
(since an element $a\in\mathcal{O}$ satisfies $\pi\left(  a\right)  =0$ if and
only if $\operatorname*{ord}a>0$). But at least one $k$-element subset $Y$ of
$X$ must satisfy $\det\left(  A_{\left[  k\right]  }^{S}\right)  \neq0$
(indeed, the matrix $A$ is invertible, so the first $k$ rows of $A$ are
$\mathbb{Q}$-linearly independent; thus, $\det\left(  A_{\left[  k\right]
}^{S}\right)  \neq0$ for some $k$-element subset $S\subseteq\left[  n\right]
$; and then we can take $Y=\rho_{X}\left(  S\right)  $) and thus
$\operatorname*{ord}\det\left(  B_{\left[  k\right]  }^{S}\right)  =0$ (by the
equivalence (\ref{pf.thm.main.7})). Hence, when $Y$ ranges over all
$k$-element subsets of $X$, the order $\operatorname*{ord}\det\left(
B_{\left[  k\right]  }^{S}\right)  $ is always $\geq0$ (by
(\ref{pf.thm.main.8})) but takes the value $0$ at least once (by the preceding
sentence). So the minimum possible value of $\operatorname*{ord}\det\left(
B_{\left[  k\right]  }^{S}\right)  $ is $0$.

But (\ref{pf.thm.main.3}) (applied to $I=\left[  k\right]  $) shows that each
$k$-element subset $Y\subseteq X$ satisfies
\[
\operatorname*{ord}\det\left(  M_{\left[  k\right]  }^{S}\right)  =-\Psi
_{\phi}\left(  \underbrace{\rho_{X}(S)}_{=Y}\right)  =-\Psi_{\phi}\left(
Y\right)  ,
\]
whence $\Psi_{\phi}\left(  Y\right)  =-\operatorname*{ord}\det\left(
M_{\left[  k\right]  }^{S}\right)  $. Therefore,%
\begin{align*}
&  \left(  \text{the }k\text{-element subsets }Y\subseteq X\text{ that
maximize }\Psi_{\phi}\left(  Y\right)  \right) \\
&  =\left(  \text{the }k\text{-element subsets }Y\subseteq X\text{ that
minimize }\operatorname*{ord}\det\left(  M_{\left[  k\right]  }^{S}\right)
\right) \\
&  =\left(  \text{the }k\text{-element subsets }Y\subseteq X\text{ that
minimize }\operatorname*{ord}\det\left(  B_{\left[  k\right]  }^{S}\right)
\right) \\
&  \ \ \ \ \ \ \ \ \ \ \ \ \ \ \ \ \ \ \ \ \left(  \text{by
(\ref{pf.thm.main.6}), since }\operatorname*{ord}\det\left(  L_{\left[
k\right]  }^{\left[  k\right]  }\right)  \text{ does not depend on }Y\right)
\\
&  =\left(  \text{the }k\text{-element subsets }Y\subseteq X\text{ that
satisfy }\operatorname*{ord}\det\left(  B_{\left[  k\right]  }^{S}\right)
=0\right) \\
&  \ \ \ \ \ \ \ \ \ \ \ \ \ \ \ \ \ \ \ \ \left(  \text{since the minimum
possible value of }\operatorname*{ord}\det\left(  B_{\left[  k\right]  }%
^{S}\right)  \text{ is }0\right) \\
&  =\left(  \text{the }k\text{-element subsets }Y\subseteq X\text{ that
satisfy }\det\left(  A_{\left[  k\right]  }^{S}\right)  \neq0\right)
\end{align*}
(since the contrapositive of the equivalence (\ref{pf.thm.main.7}) says that
$\det\left(  A_{\left[  k\right]  }^{S}\right)  \neq0$ if and only if
$\operatorname*{ord}\det\left(  B_{\left[  k\right]  }^{S}\right)  =0$). Since
$S=\rho_{X}^{-1}\left(  Y\right)  $, we can rewrite this as follows:%
\begin{align*}
&  \left(  \text{the }k\text{-element subsets }Y\subseteq X\text{ that
maximize }\Psi_{\phi}\left(  Y\right)  \right) \\
&  =\left(  \text{the }k\text{-element subsets }Y\subseteq X\text{ that
satisfy }\det\left(  A_{\left[  k\right]  }^{\rho_{X}^{-1}\left(  Y\right)
}\right)  \neq0\right)  .
\end{align*}
In other words,
\[
\text{a $k$-element subset $Y$ of $X$ is $\Psi_{\phi}$-maximizing if and only
if $\det\left(  A_{\left[  k\right]  }^{\rho_{X}^{-1}(Y)}\right)  \neq0$.}%
\]

This proves the main claim of Theorem \ref{thm.main}. It remains to show that
all stalactic minors $\det\left(  A_{\left[  k\right]  }^{\rho_{X}^{-1}%
(Y)}\right)  $ are nonnegative. This is now easy: Let $Y$ be a $k$-element
subset of $X$. Then, (\ref{pf.thm.main.5}) shows that the lowest-degree
coefficient of $\det\left(  B_{\left[  k\right]  }^{S}\right)  $ has the same
sign as that of $\det\left(  L_{\left[  k\right]  }^{\left[  k\right]
}\right)  $ (since $\det\left(  M_{\left[  k\right]  }^{S}\right)  $ has
nonnegative coefficients). But the lowest-degree coefficient of $\det\left(
L_{\left[  k\right]  }^{\left[  k\right]  }\right)  $ is nonnegative (by the
definition of $L$). Hence, so is the lowest-degree coefficient of $\det\left(
B_{\left[  k\right]  }^{S}\right)  $. Consequently, $\pi\left(  \det\left(
B_{\left[  k\right]  }^{S}\right)  \right)  $ is nonnegative (because
$\pi\left(  \det\left(  B_{\left[  k\right]  }^{S}\right)  \right)  $ is
either the lowest-degree coefficient of $\det\left(  B_{\left[  k\right]
}^{S}\right)  $ or $0$). In other words, $\det\left(  A_{\left[  k\right]
}^{S}\right)  $ is nonnegative (by (\ref{pf.thm.main.7b})). In other words,
$\det\left(  A_{\left[  k\right]  }^{\rho_{X}^{-1}(Y)}\right)  $ is
nonnegative (since $S=\rho_{X}^{-1}(Y)$). This completes our proof of Theorem
\ref{thm.main}.
\end{proof}

\section{Discussion and Questions}

When a set system is a matroid or a greedoid, numerous efficient algorithms become available for it; see \cite{KorteLovaszSchrader, Szeszler} and various other sources.
Things get even better if a matroid is representable (e.g., Lov\'asz's matroid matching algorithm \cite{Lovasz-MatMatching}).
It is to be expected that Gaussian elimination greedoids likewise have algorithmic advantages over mere strong greedoids, and perhaps that positivity adds further to this advantage.
Certainly, the broad connections of positroids to combinatorics, algebraic geometry and quantum field theory (see, e.g., \cite{AHBCGPT})
suggest that the story does not end with Theorem~\ref{thm.main}; in particular, we can ask for plabic networks generating our positroids (although probably not a single network for all $k$'s, since the matrix $A$ is not totally nonnegative). A more combinatorial version of this question is the following:

\begin{question}
    Is $\mathcal{M}_{\phi}$ a linking greedoid? (This is the greedoid analogue of a gammoid; see \cite[\S IV.2.15]{KorteLovaszSchrader} for a definition.)
\end{question}

Another question, already mentioned, concerns the fields over which $\mathcal{M}_{\phi}$ is representable. Theorem~\ref{thm.main} only shows this for $\mathbb{Q}$, and its proof relied on the sum of positive rationals being positive, which makes it hard to adapt to finite fields.
For general reasons, a Gaussian elimination greedoid over $\mathbb{Q}$ must always be a Gaussian elimination greedoid over $\mathbb{F}$ for all fields $\mathbb{F}$ of sufficiently large characteristic $p$ (just take $p$ larger than the absolute values of all minors of the matrix that represents the greedoid over $\mathbb{Q}$, after multiplying by the common denominator).
However, a good bound does not usually arise from this argument, and we can ask (e.g.) whether it suffices that the field has size $\geq \abs{X}$, as it did in \cite[Theorem 3.1]{GrinbergGEG}.

\begin{question}
    Is there a bound on the size of the ground field, or at least a meaningful bound on its characteristic, that ensures that $\mathcal{M}_{\phi}$ is a Gaussian elimination greedoid over this field?
\end{question}

\appendix

\section{\label{sec.ultra-tree}Ultra Triples as Phylogenetic Trees}

As we mentioned in Example 2 of Section \ref{sec.exa}, one example of a transformed concave
phylogenetic function is the perimeter. Originally, this was defined in
\cite{GrinbergPetrov2021} and \cite{GrinbergGEG} for any finite subset of a
so-called \emph{ultra triple}, a seemingly more general setting than a tree
with an ultrametric distance function. Nevertheless, for most practical
purposes, the general case of an ultra triple can be reduced to that of a
tree. Here are the details:

An \emph{ultra triple} (as defined in \cite[Definition 2.3]{GrinbergGEG}, but
using the notations $X,\omega,\delta$ instead of $E,w,d$) means a triple
$\left(  X,\omega,\delta\right)  $, where $X$ is a set, $\omega:X\rightarrow
\mathbb{V}$ is any function (called the \emph{weight function}), and $\delta$
is a function from $\left\{  \left(  x,y\right)  \in X^{2}\ \mid\ x\neq
y\right\}  $ to $\mathbb{V}$ that satisfies the symmetry equality%
\[
\delta\left(  a,b\right)  =\delta\left(  b,a\right)
\ \ \ \ \ \ \ \ \ \ \text{for all distinct }a,b\in X
\]
as well as the ultrametric inequality%
\[
\delta\left(  a,b\right)  \leq\max\left\{  \delta\left(  a,c\right)
,\delta\left(  b,c\right)  \right\}  \ \ \ \ \ \ \ \ \ \ \text{for all
distinct }a,b,c\in X.
\]
(The function $\delta$ is called the \emph{distance function} of the ultra
triple, and its value $\delta\left(  a,b\right)  $ is called the
\emph{distance} between $a$ and $b$.) We shall furthermore require the set $X$
to be finite. Given an ultra triple $\left(  X,\omega,\delta\right)  $ and a
subset $Y\subseteq X$, we define the \emph{perimeter} $\operatorname*{per}%
\left(  Y\right)  $ (denoted $\operatorname*{PER}\left(  Y\right)  $ in
\cite[Definition 2.6]{GrinbergGEG}) to be $\sum\limits_{x\in Y}\omega\left(
x\right)  +\sum\limits_{\left\{  x,y\right\}  \subseteq Y}\delta\left(
x,y\right)  $, where the second sum ranges over all $2$-element subsets
$\left\{  x,y\right\}  $ of $Y$. On the other hand, an \emph{ultrametric tree}
shall mean a $6$-tuple $\left(  T,r,X,w,\ell,R\right)  $ consisting of a finite tree
$T=\left(  V,E\right)  $, a root $r\in V$, a set $X$ of leaves of $T$, two
maps $w:X\rightarrow\mathbb{V}$ and $\ell:E\rightarrow\mathbb{V}_{\geq0}$, and
a constant $R\in\mathbb{V}$ with the property that%
\begin{equation}
d_{T,\ell}\left(  r,y\right)  =R\ \ \ \ \ \ \ \ \ \ \text{for each }y\in
X.\label{eq.ultratree.dry=R}%
\end{equation}
Here, the tree-based distance $d_{T,\ell}\left(  x,y\right)  $ between two
vertices $x,y$ of $T$ is defined by $d_{T,\ell}\left(  x,y\right)
:=\sum_{e\in E\cap\left[  x\rightarrow y\right]  }\ell\left(  e\right)  $. Given
such an ultrametric tree, the perimeter $\operatorname*{PER}\left(  Y\right)
$ of a subset $Y\subseteq X$ was defined in Section \ref{sec.exa}, with
$d_{T,\ell}$ used as distance function $d$.

We now claim the following:

\begin{proposition}
\label{prop.tree=ultra}\ \ 

\begin{enumerate}
\item[\textbf{(a)}] If $\left(  T,r,X,w,\ell,R\right)  $ is an ultrametric
tree, then $\left(  X,w,d_{T,\ell}\right)  $ is an ultra triple (strictly speaking, the $d_{T,\ell}$ here means the restriction of $d_{T,\ell}$ to
 $\left\{  \left(  x,y\right)  \in X^{2}\ \mid\ x\neq
y\right\}  $). Moreover, the perimeter functions $\operatorname{PER}$ and $\operatorname{per}$ of the ultrametric tree and the ultra triple, respectively, coincide. 

\item[\textbf{(b)}] Conversely, if $\left(  X,\omega,\delta\right)  $ is an
ultra triple with $\delta(x,y)\geq0$ for all distinct $x,y\in X$, then there
exists an ultrametric tree $\left(  T,r,X,2\omega
,\ell,R\right)  $ such that \begin{align}\label{eq:exact_dist_iden}
    d_{T,\ell}\left(  x,y\right)  =2\delta\left(  x,y\right)
\ \ \ \ \ \ \ \ \ \ \text{for all distinct }x,y\in X
\end{align}
and%
\[
\operatorname*{PER}\left(  Y\right)  =2\operatorname*{per}\left(  Y\right)
\ \ \ \ \ \ \ \ \ \ \text{for all }Y\subseteq X.
\]
(The function $2\omega$ is defined by $\left(  2\omega\right)  \left(
x\right)  :=2\omega\left(  x\right)  $ for all $x\in X$.)
\end{enumerate}
\end{proposition}

\begin{proof}
[Proof sketch.] \textbf{(a)} The only part that is not obvious is that
$\left(  X,w,d_{T,\ell}\right)  $ is an ultra triple. This follows by the same argument as in
\cite[Example 9]{GrinbergPetrov2021}, which works unchanged over
$\mathbb{V}$. The claim simplifies here: Since the $d_{T,\ell}\left(
r,y\right)  =R$ requirement was not imposed in \cite[Example 9]%
{GrinbergPetrov2021}, the definition of the distance function $d$ in
\cite[Example 9]{GrinbergPetrov2021} was
\[
d\left(  x,y\right)  =d_{T,\ell}\left(  x,y\right)  -d_{T,\ell}\left(
x,r\right)  -d_{T,\ell}\left(  y,r\right)
\]
(our $d_{T,\ell}$ was called $\lambda$ in \cite[Example 9]{GrinbergPetrov2021}%
). However, in the presence of condition (\ref{eq.ultratree.dry=R}), the two
subtrahends $d_{T,\ell}\left(  x,r\right)  $ and $d_{T,\ell}\left(
y,r\right)  $ are constant and thus can be removed when checking the
ultrametric inequality. \medskip

\textbf{(b)} (Compare Lemin \cite{Lemin}.)
The construction is
recursive. We prove the stronger claim that the tree can be chosen with
\begin{align}
R=\max\left(\{0\}\cup\{\delta(x,y)\mid x,y\in X,\ x\neq y\}\right).
\label{eq.R=}
\end{align}
If $\left\vert X\right\vert \leq1$, then a $1$-vertex tree with $R=0$ will do.
Otherwise, by \cite[Proposition 8.6]{GrinbergGEG}, we can decompose $\left(
X,\omega,\delta\right)  $ as follows:
Let $\alpha = R$ be the largest of all
distances $\delta\left(  x,y\right)  $ between distinct $x,y\in X$. Let $\left\{
a_{1},a_{2},\ldots,a_{m}\right\}  $ be a maximum-size $\alpha$-clique (i.e.,
set of elements whose pairwise distances are $\alpha$). For each $i\in\left[
m\right]  $, let $X_{i}$ be the open ball $B_{\alpha}^{\circ}\left(
a_{i}\right)  $ (that is, the set consisting of $a_{i}$ and all elements of
$X$ at distance $<\alpha$ from $a_{i}$), and let $\left(  X_{i},\omega
_{i},\delta_{i}\right)  $ be the restriction of the ultra triple $\left(
X,\omega,\delta\right)  $ to this subset $X_{i}$. Then, \cite[Proposition 8.6
\textbf{(b)}]{GrinbergGEG} shows that the sets $X_{1},X_{2},\ldots,X_{m}$ form
a set partition of $X$, and \cite[Proposition 8.6 \textbf{(e)}]{GrinbergGEG}
shows that the distance between any two elements of $X$ lying in different
blocks of this set partition is $\alpha$.

Furthermore, \cite[Proposition 8.6 \textbf{(c)}]{GrinbergGEG} shows that these
blocks all have sizes $\left\vert X_{i}\right\vert <\left\vert X\right\vert $.
Thus, we can apply the induction hypothesis to each of these ultra triples
$\left(  X_{i},\omega_{i},\delta_{i}\right)  $, and conclude that there exists
an ultrametric tree $\left(  T_{i},r_{i},X_{i},2\omega_{i},\ell_{i}%
,R_{i}\right)  $ with the properties that
\begin{equation}
d_{T_{i},\ell_{i}}\left(  x,y\right)  =2\delta\left(  x,y\right)
\ \ \ \ \ \ \ \ \ \ \text{for all distinct }x,y\in X_{i}\label{pf.prop.tree=ultra.IH1}%
\end{equation}
(since $\delta_i$ is just a restriction of $\delta$)
and%
\begin{equation}
\operatorname*{PER}\left(  Y\right)  =2\operatorname*{per}\left(  Y\right)
\ \ \ \ \ \ \ \ \ \ \text{for all }Y\subseteq X_{i}%
\label{pf.prop.tree=ultra.IH2}%
\end{equation}
(here, $\operatorname{per}\left(Y\right)$ has the same value whether computed in $\left(X,\omega,\delta\right)$ or in $\left(X_i,\omega_i,\delta_i\right)$).
Here, the stronger induction hypothesis gives
\[
R_i=\max\left(\{0\}\cup\{\delta(x,y)\mid x,y\in X_i,\ x\neq y\}\right)
\leq\alpha,
\]
since $\alpha\geq0$ is the largest distance in $X$.
Consider these trees $\left(  T_{i},r_{i},X_{i},2\omega_{i},\ell_{i}%
,R_{i}\right)  $; write $T_i=(V_i,E_i)$, and assume WLOG that their vertex sets are disjoint.

Now, define a new tree $T=\left(  V,E\right)  $ by grafting all these $m$
trees $T_{1},T_{2},\ldots,T_{m}$ onto a single new root $r$, which shall have
$r_{1},r_{2},\ldots,r_{m}$ as its children. The edges joining the new root $r$
to $r_{1},r_{2},\ldots,r_{m}$ shall be denoted by $e_{1},e_{2},\ldots,e_{m}$.
Define a length function $\ell:E\rightarrow\mathbb{V}_{\geq0}$ by gluing together the
functions $\ell_{i}:E_{i}\rightarrow\mathbb{V}_{\geq0}$ and setting%
\[
\ell\left(  e_{i}\right)  :=\alpha-R_{i}\geq0\ \ \ \ \ \ \ \ \ \ \text{for each
}i\in\left[  m\right]  .
\]
Then, $\left(  T,r,X,2\omega,\ell,\alpha\right)  $ is an ultrametric tree, and
it is easy to see that every pair of distinct $x,y\in X$ satisfies%
\[
d_{T,\ell}\left(  x,y\right)  =%
\begin{cases}
2\alpha, & \text{if }x\in X_{i}\text{ and }y\in X_{j}\text{ for }i\neq j;\\
d_{T_{i},\ell_{i}}\left(  x,y\right)  , & \text{if }x,y\in X_{i}\text{ for some }i.
\end{cases}
\]
Hence, by (\ref{pf.prop.tree=ultra.IH1}) and \cite[Proposition 8.6 \textbf{(e)}]{GrinbergGEG}, we easily obtain%
\[
d_{T,\ell}\left(  x,y\right)  =2\delta\left(  x,y\right)
\ \ \ \ \ \ \ \ \ \ \text{for all distinct }x,y\in X.
\]
Thus, it follows easily that
\[
\operatorname*{PER}\left(  Y\right)  =2\operatorname*{per}\left(  Y\right)
\ \ \ \ \ \ \ \ \ \ \text{for all }Y\subseteq X.
\]
This completes the induction step, so the proof of part \textbf{(b)} is complete.
\end{proof}

The $\delta\left(x,y\right) \geq 0$ assumption in Proposition~\ref{prop.tree=ultra} \textbf{(b)} is necessary for the
distance identity \eqref{eq:exact_dist_iden}, since tree-based distances are sums of nonnegative edge lengths and hence cannot be negative.
However, for an arbitrary
ultra triple $\left(X,\omega,\delta\right)$, we can choose
\[
c:=\max\left(\{0\}\cup\{-\delta(x,y)\mid x,y\in X,\ x\neq y\}\right),
\]
and set $\delta_c(x,y):=\delta(x,y)+c$ for all distinct $x,y\in X$.
Adding the same constant to all distances preserves the ultrametric
inequality, so $\left(X,\omega,\delta_c\right)$ is an ultra triple with
nonnegative distances. Let $\operatorname{per}_c$ denote its perimeter
function.
Proposition~\ref{prop.tree=ultra} \textbf{(b)} supplies an ultrametric tree whose perimeter satisfies
\[
\operatorname{PER}(Y)=2\operatorname{per}_c(Y)
=2\operatorname{per}(Y)+2\binom{|Y|}{2}c
\qquad\text{for all }Y\subseteq X.
\]
For each fixed cardinality $|Y|$, the last summand is constant and
multiplication by $2$ is strictly increasing in $\mathbb{V}$. Thus,
$\operatorname{PER}$ and $\operatorname{per}$ have exactly the same maximizing
$k$-element subsets for each given $k \in \mathbb{N}$.
Thus, as we claimed in Example 2 of Section~\ref{sec.exa}, our finite ultra triple $\left(X,\omega,\delta\right)$ has an ultrametric tree model that has the same perimeter-maximizing
$k$-element subsets as the original ultra triple.


\section{Perimeter as a Transformed Concave Phylogenetic Function}\label{app:PER}

Here we provide the details showing that $\operatorname{PER}$ is indeed a transformed concave phylogenetic function in Example 2 of Section~\ref{sec.exa}.
As in that example, we assume that every $x\in X$ has an incoming edge; if necessary, add a new root joined to the old root by a zero-length edge.
Recall that the distance between two vertices $u,v \in V$ is defined by $d(u,v) := \sum_{e \in E \cap [u \to v]}\ell(e)$, and the ultrametric assumption requires that there exists $R \in \VV$ such that $d(r,y) = R$ for every $y \in X$.
We will prove the equality \eqref{eq:PER_tcpf}.

For any subset $Y \subseteq X$, by definition of $\operatorname{PER}$, we have \begin{align}
    \operatorname{PER}(Y) &= \sum_{x \in Y}w(x)+\sum_{\set{x,y} \subseteq Y}\underbrace{d(x,y)}_{\ \ =\sum_{e \in E \cap [x \to y]}\ell(e)} \nonumber \\
    &= \sum_{x \in Y}w(x)+\sum_{\set{x,y} \subseteq Y}\ \ \sum_{e \in E \cap [x \to y]}\ell(e) \nonumber \\
    &= \sum_{x \in Y}w(x)+\sum_{e \in E}\ \ \sum_{\substack{\set{x,y} \subseteq Y; \\ e \in [x\to y]}}\ell(e) \nonumber \\
    &= \sum_{x \in Y}w(x)+\sum_{e \in E}m_Y(e)\ell(e),\label{eq:PER1}
\end{align} where $m_Y(e)$ denotes the number of $2$-element subsets $\set{x,y}$ of $Y$ such that $e \in [x \to y]$.

Let $e \in E$ be any edge. Then, two given leaves $x,y \in X$ satisfy $e \in [x \to y]$ if and only if one of them belongs to $X(e)$ and the other does not (because $e \in [x \to y]$ means that the removal of the edge $e$ disconnects $x$ and $y$; but this means that exactly one of $x$ and $y$ ends up in the same connected component as the root while the other does not). Thus, a $2$-element subset $\set{x,y}$ of $Y$ satisfies $e \in [x\to y]$ if and only if one of $x$ and $y$ belongs to $Y \cap X(e)$ while the other belongs to $Y \setminus X(e)$. Hence, $m_Y(e)$ can be equivalently described as the number of pairs $(x,y)$ with $x \in Y \cap X(e)$ and $y \in Y \setminus X(e)$. Therefore, \begin{align}\label{eq:PER2}
    m_Y(e) = \abs{Y \cap X(e)}\cdot \abs{Y \setminus X(e)} = \abs{Y \cap X(e)}\cdot \tup{\abs{Y}-\abs{Y \cap X(e)}}.
\end{align} Since $e \in E$ was arbitrary, we have proved equality \eqref{eq:PER2} for all $e \in E$. Hence, \begin{align}
    \sum_{e \in E}m_Y(e)\ell(e) &= \sum_{e \in E}\tup{\abs{Y \cap X(e)}\cdot \tup{\abs{Y}-\abs{Y \cap X(e)}}}\ell(e) \nonumber \\
    &= \abs{Y}\sum_{e \in E}\abs{Y \cap X(e)}\ell(e)-\sum_{e \in E}\tup{\abs{Y \cap X(e)}}^2\ell(e).\label{eq:PER3}
\end{align} 

Now, for each $e \in E$, the value $\abs{Y \cap X(e)}$ is the number of leaves $y \in Y$ whose path from the root $r$ contains $e$. That is, \begin{align*}
    \abs{Y \cap X(e)} 
    = \sum_{\substack{y \in Y; \\ e \in [r \to y]}} 1.
\end{align*}
Thus, \begin{align*}
    \sum_{e \in E}\abs{Y \cap X(e)}\ell(e)
    &= \sum_{e \in E} \sum_{\substack{y \in Y; \\ e \in [r \to y]}} 1\, \ell(e)
    = \sum_{y \in Y}\ \ \underbrace{\sum_{e \in E \cap [r \to y]}\ell(e)}_{=d(r,y)=R}
    = \sum_{y \in Y}R = R\abs{Y}.
\end{align*} Substituting this into \eqref{eq:PER3} yields \begin{align}\label{eq:PER4}
    \sum_{e \in E}m_Y(e)\ell(e) = \abs{Y}^2R - \sum_{e \in E}\tup{\abs{Y \cap X(e)}}^2\ell(e).
\end{align}

Next, recall that $w(e)$ is the ``edge-mark'' of the weight function $w$ (that is, if the
endpoint of $e$ further away from $r$ is a leaf $x\in X$, then $w\left(
e\right)  :=w\left(  x\right)  $; in all other cases, $w\left(  e\right)
:=0$). Since each $x \in X$ has an incoming edge, this yields that each $x \in X$ satisfies
\begin{align}
    \sum_{e \in E \cap [r\to x]} w\tup{e} = w\tup{x}
    \label{eq.edgemark-sum}
\end{align}
(since the last edge of the path $[r \to x]$ has edge-mark $w(x)$, while all other edges of this path have edge-mark $0$).
Now, \begin{align}
    \sum_{e \in E}\underbrace{\abs{Y \cap X(e)}}_{=\sum_{\substack{y \in Y; \\ e \in [r \to y]}} 1}w(e)
    &= \sum_{e \in E}\ \ \sum_{\substack{y \in Y; \\ e \in [r \to y]}} 1\, w(e) \nonumber \\
    &= \sum_{y \in Y}\ \ \sum_{e \in E \cap [r\to y]}w(e)
    = \sum_{x \in Y}\ \ \sum_{e \in E \cap [r\to x]}w(e) \nonumber \\
    &= \sum_{x \in Y}w(x) \qquad \left(\text{by \eqref{eq.edgemark-sum}}\right).\label{eq:PER5}
\end{align}
And so, substituting \eqref{eq:PER4} and \eqref{eq:PER5} into \eqref{eq:PER1} yields \begin{align*}
    \operatorname{PER}(Y) &= \sum_{e \in E}\abs{Y \cap X(e)}w(e) + \abs{Y}^2R - \sum_{e \in E}\tup{\abs{Y \cap X(e)}}^2\ell(e) \\
    &= R\cdot \abs{Y}^2 + \sum_{e \in E}\tup{-\ell(e)\tup{\abs{Y \cap X(e)}}^2+\abs{Y \cap X(e)}\cdot w(e)} \\
    &= R\cdot \abs{Y}^2 + \sum_{e \in E}\phi_e(\abs{Y \cap X(e)}) \\
    &= R\cdot \abs{Y}^2 + \Psi_{\phi}(Y),
\end{align*} where $\phi_e(i) = -\ell(e)\cdot i^2+i\cdot w(e)$. Thus, equality~\eqref{eq:PER_tcpf} is proved, as desired.

\subsection*{Acknowledgments}

We thank Kerry Manson, Vincent Moulton and Mike Steel for helpful and relevant
conversations about phylogenetic diversity in 2022. DG acknowledges the
2021-22 Antelo Devereux Award for Junior Faculty under whose auspices this
project was started.

\bibliographystyle{alphaurl}
\bibliography{bib}

\section*{AI Disclosure}

GPT-6.1 Sol has contributed the proof of Theorem~\ref{thm.main} as well as the
nonnegativity statement in that theorem. It has also found some of the
examples of concave phylogenetic functions. The writing is our own, except
for parts of Example~\ref{exa.not-totally-nonnegative},
the reduction of the Moulton--Semple--Steel result in Section~\ref{sec.exa},
and the last paragraph of Appendix~\ref{sec.ultra-tree}.

\end{document}